\documentclass[letterpaper,12pt]{amsart}

\usepackage[margin=1in]{geometry}
\usepackage{amsmath,amsthm,amssymb, mathtools}
\usepackage{xspace,xcolor}
\usepackage[breaklinks,colorlinks,citecolor=teal,linkcolor=teal,urlcolor=teal,pagebackref,hyperindex]{hyperref}
\usepackage[alphabetic]{amsrefs}
\usepackage{comment}
\usepackage{xcolor}
\usepackage{enumerate}
\usepackage[all]{xy}
\usepackage{tikz-cd}
\usepackage{kotex}
\usepackage{color}
\usepackage{comment}
\usepackage{cleveref}

\theoremstyle{plain}
\newtheorem{theo}{Theorem}[section]

\newtheorem{lemm}[theo]{Lemma}
\newtheorem{prop}[theo]{Proposition}
\newtheorem{coro}[theo]{Corollary}

\theoremstyle{definition}
\newtheorem{defi}[theo]{Definition}

\theoremstyle{remark}
\newtheorem{rema}[theo]{Remark}

\newcommand{\HH}{\mathbb{H}}
\newcommand{\PP}{\mathbf{P}}
\newcommand{\QQ}{\mathbf{Q}}

\newcommand{\CC}{\mathbf{C}}

\newcommand{\DD}{\mathbf{D}}

\newcommand{\ZZ}{\mathbf{Z}}

\newcommand{\cD}{\mathcal{D}}
\newcommand{\cE}{\mathcal{E}}

\newcommand{\cH}{\mathcal{H}}

\newcommand{\cM}{\mathcal{M}}

\newcommand{\cO}{\mathcal{O}}
\newcommand{\cP}{\mathcal{P}}

\newcommand{\cU}{\mathcal{U}}
\newcommand{\cX}{\mathcal{X}}
\newcommand{\cY}{\mathcal{Y}}

\newcommand{\fm}{\mathfrak{m}}

\newcommand{\lsta}{_{*}}

\newcommand{\sta}{^{*}}

\newcommand{\dual}{^{\vee}}

\DeclareMathOperator{\Hom}{Hom}

\DeclareMathOperator{\Ann}{Ann}

\DeclareMathOperator{\coker}{coker}

\DeclareMathOperator{\Sym}{Sym}

\DeclareMathOperator{\im}{im}

\DeclareMathOperator{\Gr}{Gr}
\DeclareMathOperator{\gr}{gr}

\DeclareMathOperator{\Proj}{Proj}

\newcommand{\de}{\partial}

\DeclareMathOperator{\GL}{GL}

\DeclareMathOperator{\prim}{prim}

\DeclareMathOperator{\IC}{IC}
\DeclareMathOperator{\IH}{IH}

\usepackage{soul}

\begin{document}
	\thanks{The first author was partially supported by the Simons Collaboration grant \textit{Moduli of Varieties}. The second author was partially supported by a Simons Dissertation Fellowship.}

	\author{Hyunsuk Kim}
	
	\address{Department of Mathematics, Imperial College London, 180 Queen’s Gate, London SW7 2AZ, UK}
	
	\email{h.kim2@imperial.ac.uk}	

    \author{Anda Tenie}

    \address{Department of Mathematics, Harvard University, 1 Oxford Street, Cambridge, MA 02138, USA}
	
	\email{astenie@math.harvard.edu}

	
\begin{abstract} 
We prove a generic Torelli theorem for hypersurfaces of degree $d$ in $\PP^{n}$ with a single ordinary double point except for an explicit list of pairs $(n,d).$ This extends the methods of Donagi to the one-nodal setting, one of the key inputs being nodal versions of the symmetrizer lemma. Along the way, we describe the cohomology of arbitrary singular hypersurfaces in terms of Hodge ideals. As an application of our results, we compare the GIT and Baily--Borel compactifications of hypersurfaces and describe how the GIT compactification can be recovered using the Griffiths line bundle on the normalization of the Baily--Borel compactification.

\end{abstract} 
	
\title[Generic Torelli for one-nodal hypersurfaces]{Generic Torelli for one-nodal hypersurfaces}
	
\maketitle
	
\setcounter{tocdepth}{1}
\tableofcontents 

%\addcontentsline{toc}{section}{Bibliography}

\section{Introduction}
The global Torelli problem asks whether one can recover a variety from the linear-algebraic data attached to it such as its polarized Hodge structure. Torelli theorems are known for several important classes of varieties, including smooth projective curves, K3 surfaces, smooth cubic threefolds and fourfolds, and hyperkähler manifolds. These results have had numerous applications in understanding the geometry of moduli spaces via period maps and in studying their special loci, compactifications, and birational geometry.

Consider the case of smooth hypersurfaces of degree $d$ in $\PP^n$, and let $\cM_{n,d}$ denote their moduli space. The period map
$$ \cP_{n,d} \colon \cM_{n,d} \to \Gamma \backslash \cD_{n,d}$$
assigns to each hypersurface $X$ the polarized Hodge structure on its primitive middle cohomology $H_{\prim}^{n-1}(X, \ZZ).$ Our starting point is an influential result of Donagi \cite{donagi:generic-torelli} which shows generic injectivity of the period map outside several explicit families of pairs $(n,d)$. In other words, a general hypersurface in each nonexceptional numerical family is determined by its period data. Combining Donagi's work with a subsequent result of Cox and Green \cite{Cox-Green} gives:

\begin{theo}[\cite{donagi:generic-torelli, Cox-Green}]
Let $n, d \geq 3$. The period map $\cP_{n,d} \colon \cM_{n,d} \to \Gamma \backslash \cD_{n,d}$ is generically injective with the following possible exceptions:
\begin{enumerate}
\item $(n,d)= (3,3)$, 
\item $n+1$ is divisible by $d$,
\item $d = 4$ and $n-1$ is divisible by $4$.
\end{enumerate}
\end{theo}

More recent work of Voisin \cite{MR4379048} reduced the unresolved cases to finitely many pairs of degree and dimension.

Whenever generic Torelli holds, the period map gives a birational identification of the moduli space with its period image. One can then ask how their compactifications compare, and how the induced rational map behaves along the boundary.  This led to several results on the birational geometry of moduli spaces for low degrees and dimensions, where the period spaces admit a natural arithmetic compactification from the Satake--Baily--Borel theory (\cite{ACT11,Looijenga-fourfold, Laza-fourfold, Laza-OGrady-K3, Laza-OGrady-K32, ADL:quartic} to list a few). In our case, it is natural to study the rational map between the GIT moduli space and the Baily--Borel compactification of the period image, constructed by \cite{BFMT25}:
    $$ \overline{\cP}_{n,d} \colon \overline{\cM}_{n,d}^{\mathrm{GIT}} \dashrightarrow \overline{\cM}_{n,d}^{\mathrm{BB}}.$$
    For pairs $(n,d)$ for which generic Torelli holds for smooth degree-$d$ hypersurfaces in $\mathbb P^n$, this map is birational.

Park precisely analyzes the domain of definition of this compactified period map in \cite{park2026:period-map-domain-defi} by comparing two natural polarizations on the moduli space coming from geometric invariant theory and Hodge theory. For $(n,d) \neq (3,3)$, the domain of definition consists of hypersurfaces with at worst nodal singularities if $n$ is even, and of hypersurfaces whose minimal exponent is at least $\frac{n-1}{2}$ if $n$ is odd (see \cite{park2026:period-map-domain-defi}*{Theorem 1.1 and Lemma 3.2}).

In particular, in both cases the compactified period map is defined along the locus $\cM_{n,d}^{\textnormal{nodal}}$ of hypersurfaces with at worst nodal singularities. This locus includes smooth hypersurfaces and hypersurfaces with any number of nodes. Already the locus of hypersurfaces with at most one node contains every codimension-one point of $\overline{\cM}_{n,d}^{\textnormal{GIT}}$ (see \cite{park2026:period-map-domain-defi}*{Proposition 4.1}). The one-nodal locus then gives a starting point for comparing the two compactifications beyond the smooth locus. The natural question we ask is whether the extended period map still distinguishes general hypersurfaces along this boundary.

For a hypersurface $X$ with exactly one node, the relevant Hodge-theoretic invariant is the middle primitive intersection cohomology, which defines a period map:
$$ \cP_{n,d}^{\textnormal{1-node}} \colon \cM_{n,d}^{\textnormal{1-node}} \to \Gamma' \backslash \cD_{n,d}', \qquad [X] \mapsto [\IH_{\prim}^{n-1}(X, \ZZ)].$$
Here, $\cM^{\textnormal{1-node}}$ is the moduli space of degree $d$ hypersurfaces in $\PP^{n}$ with exactly one node, and $\Gamma' \backslash \cD_{n,d}'$ is the period space for the intersection cohomology of these hypersurfaces. 

With rational coefficients, the intersection cohomology identifies with the pure part of the middle singular cohomology:
$$ \IH^{n-1}(X, \QQ) \simeq \gr_{n-1}^{W} H^{n-1}(X, \QQ). $$ If $n$ is odd, $X$ is a rational homology manifold and so $ H^{n-1}(X, \QQ) \simeq \IH^{n-1}(X, \QQ).$ The local monodromy is finite, and the period map extends across the one-nodal locus into $\Gamma \backslash \cD_{n,d}$. Note the primitive limiting Hodge structure consists of $\IH_{\prim}^{n-1}(X, \QQ)$ together with one extra Hodge class coming from the vanishing cycle. If $n$ is even, the monodromy around the nodes is infinite, so the period map $\overline{\cP}_{n,d}$ maps the boundary $\cM_{n,d}^{\textnormal{1-node}}$ into the Baily--Borel boundary.

To understand the extended period map along the one-nodal boundary, we ask whether it still distinguishes general one-nodal hypersurfaces. As we explain in Section \ref{section:Baily-Borel}, the construction of Bakker--Filipazzi--Mauri--Tsimerman \cite{BFMT25} shows that two one-nodal hypersurfaces with the same image in the Baily--Borel compactification have isomorphic primitive intersection cohomologies as unpolarized rational Hodge structures. Thus, if this Hodge structure determines a very general one-nodal hypersurface, its image in the Baily--Borel compactification does as well. In this vein, it is natural to ask whether the period map $\cP_{n,d}^{\textnormal{1-node}}$ satisfies generic Torelli. Our main theorem gives an affirmative answer:
    \begin{theo} \label{theo:main-theorem}
Let $n, d \geq 3$ be positive integers. The map $\cP_{n,d}^{\textnormal{1-node}} \colon \cM_{n,d}^{\textnormal{1-node}} \to \Gamma' \backslash \cD_{n,d}'$ is generically injective with the following possible exceptions:
\begin{enumerate}
\item $(n,d)\in \{(3,3), (4,3), (4,4),(6,3)\},$ 
\item $n+1$ is divisible by $d,$
\item $d = 4$ and $n-1$ is divisible by $4.$
\end{enumerate}
In particular, for the nonexceptional pairs, the compactified period map $\overline{\cP}_{n,d}$ on $\cM_{n,d}^{\textnormal{1-node}}$ is also generically injective and the images of the two period maps $\cP_{n,d}^{\textnormal{1-node}}$ and $\overline{\cP}_{n,d}|_{\cM_{n,d}^{\textnormal{1-node}}}$ are birationally identified.
\end{theo}

The exceptional cases (2) and (3) are identical to those in \cite{donagi:generic-torelli, Cox-Green} and come from similar limitations of their method. We refer to Remark \ref{rema: exceptional} for a discussion of these exceptional cases.

\begin{rema} \label{rema:rational-unpolarised}
Even though Theorem \ref{theo:main-theorem} is stated in terms of integral Hodge structures parallel to the result of Donagi, this theorem gives a generic Torelli theorem in terms of \textit{rational Hodge structures}, since the method relies on the study of complex variations of Hodge structures. As in the smooth case, for a very general one-nodal hypersurface, the middle primitive intersection cohomology has a unique polarization (up to scalar) in the cases above (see \cite{MR4379048}*{Remarks 0.1 and 0.3}). Therefore, a very general one-nodal hypersurface can be recovered from its middle intersection cohomology as a rational unpolarized Hodge structure. We do not assert that the identification between period images on the boundary extends over the entire one-nodal locus (see Section \ref{section:Baily-Borel} for further discussion).
\end{rema}

We obtain an infinitesimal Torelli result for hypersurfaces with arbitrary number of nodes outside four pairs $(n,d)$ (see Proposition \ref{prop:infinitesimal-Torelli}). Using this, we show that the nodal locus admits an open immersion to the normalization of the Baily--Borel compactification in these cases.

\begin{prop} \label{prop:GIT-as-Proj-of-Griffiths}
    Let $n,d \geq 3$ be positive integers such that the period map $\cP_{n,d}$ is generically injective. Let $U=\cM_{n,d}^{\textnormal{nodal}}$ be the locus of hypersurfaces with at worst nodal singularities, including smooth hypersurfaces. When $(n,d)\in\{(4,3),(4,4),(6,3)\}$, consider instead $U=\cM_{n,d}^{\leq \textnormal{1-node}}$. 
\begin{enumerate}
    \item The compactified period map induces an open immersion of $U$ into $(\overline{\cM}_{n,d}^{\textnormal{BB}})^{\nu}$, the normalization of the Baily--Borel compactification of the period image. 
    \item Let $\cH$ be the union of divisors in $(\overline{\cM}^{\textnormal{BB}}_{n,d})^{\nu} \setminus U$. Then we have the following identification of the GIT moduli space of hypersurfaces:
    $$ \overline{\cM}_{n,d}^{\textnormal{GIT}} = \Proj \bigoplus_{m \geq 0} H^{0}((\overline{\cM}^{\textnormal{BB}}_{n,d})^{\nu} \setminus \cH, \eta^{\otimes m}), $$
    where $\eta$ is the pull-back of a suitable multiple of the Griffiths line bundle on $\overline{\cM}^{\textnormal{BB}}_{n,d}$ (see \cite{BFMT25}*{\S1.1.1} for the definition). The algebra on the right hand side is isomorphic to the section ring of $\eta \otimes \cO_{(\overline{\cM}^{\textnormal{BB}}_{n,d})^{\nu}}(\alpha \cH)$ for $\alpha \gg 0$.
\end{enumerate}
\end{prop}

\begin{rema}
Suppose $n$ is even. Then the nodal locus is the entire domain of definition of $\overline{\cP}_{n,d}$ by \cite{park2026:period-map-domain-defi}*{Theorem 1.1}. Therefore, outside the three exceptional pairs above, the open immersion in part (1) is defined on the entire domain of definition of $\overline{\cP}_{n,d}$.
\end{rema}

The above proposition is a parallel version of Looijenga's description in \cite{Looijenga-compactification}*{Theorem 7.6} to the Hermitian symmetric domain case. In this case, the description above provides good understandings of GIT moduli spaces using the Satake--Baily--Borel type interpretation of the right hand side. In the classical case, the divisor $\cH$ usually corresponds to an arithmetically meaningful divisor on the period domain (see \cite{Shah80,Laza-fourfold, Looijenga-fourfold, Laza-OGrady-K3, Laza-OGrady-K32, ADL:quartic} to list a few among numerous results). A parallel description of the right hand side in the general setting in the sense of \cite{BFMT25} is lacking at this moment.

We now sketch the proof of the main theorem. Our proof is inspired by the method of Donagi \cite{donagi:generic-torelli} which proves the result for smooth hypersurfaces.
We reconstruct a general one-nodal hypersurface from the differential of its period map. This follows the general philosophy from the smooth case that the differential of the period map contains algebraic information that is difficult to see in the period point itself. However, each step of the proof now acquires a different algebraic form due to the presence of a node, which represents the key difficulty in the singular case.

Once we establish infinitesimal Torelli in Proposition~\ref{prop:infinitesimal-Torelli}, it follows as in Donagi's argument that, to show that the map $\cP_{n,d}^{\textnormal{1-node}}$ is generically injective, it suffices to show that the defining equation $f$ can be recovered from the infinitesimal data of the period map. Note that the differential of the period map at $[X]$ is given by
$$ d\cP_{n,d}^{\textnormal{1-node}} \colon T_{[X]}(\cM^{\textnormal{1-node}}) \to \bigoplus_{p+q = n-1} \Hom( \IH^{p,q}_{\prim}(X), \IH^{p-1, q+1}_{\prim}(X)).$$

The first difference from the smooth case is the algebraic description of the source of $d\cP_{n,d}^{\textnormal{1-node}}.$ 
Write $X=V(f)\subset\PP^n$ and $R=\CC[w,x_1,\ldots,x_n],
$ and let $I$ be the ideal of the node and $J$ the Jacobian ideal. When considering the tangent space to the moduli, we need to consider only the first-order equisingular directions, in which the ordinary double point is allowed to move. At a general point, these are parametrized by $(I/J)_d$ while, in comparison, for a smooth hypersurface Donagi works with the degree $d$ piece $(R/J)_d$ of the Jacobian ring.

In Section \ref{sect: Hodge str}, we recall results \cite{Dimca-saito:rational-integral1, DSW:A-generalizationII, Wotzlaw:thesis} which yield an algebraic description of the Hodge-graded pieces of the singular cohomology of hypersurfaces $X$. In the smooth case, the fundamental observation of Carlson and Griffiths \cite{Carlson-Griffiths:infinitesimal} is that the pole order filtration on the sheaf of meromorphic functions $\cO_{\PP^{n}}(\ast X)$ with poles along $X$ determines the Hodge filtration on the cohomology of the complement $\PP^n\setminus X$, and hence, via the residue map, the primitive cohomology of $X$. This leads to the classical description of the primitive Hodge groups in terms of graded pieces of the Jacobian ring.

If $X \subset \PP^{n}$ is singular, this is no longer the case. However, the sheaf $\cO_{\PP^{n}}(\ast X)$ underlies a natural mixed Hodge module in the sense of Saito \cite{saito1988modulesdeHodge, saito1990mixedHodgemodules}, which gives the Hodge filtration $F_{i} \cO_{\PP^{n}}(\ast X)$ by coherent sheaves. This filtration coincides with the pole order filtration if and only if $X$ is smooth and the difference between these two filtrations is measured by the Hodge ideals of $X$ \cite{MP:Hodge-ideals} (see \S\ref{sect: Hodge str}). Using the Hodge filtration instead of the pole order filtration, one gets a description of the singular cohomology of arbitrary hypersurfaces $X$ in terms of the Hodge ideals of $X$. Though the formulation using Hodge ideals in the general case does not play a crucial role towards the proof of our result, we nonetheless decided to take this write-up as an opportunity to recast the results from \cite{Dimca-saito:rational-integral1, DSW:A-generalizationII, Wotzlaw:thesis}, by spelling out these calculations in terms of Hodge ideals, which were developed later in \cite{MP:Hodge-ideals}.

We then specialize to the case when the hypersurface $X$ has a single node, and express the relevant Hodge-graded pieces of the intersection cohomology and the singular cohomology of $X$ in terms of graded pieces involving $R, I,$ and $J$.

Carrying the computation out in the relative setting allows us to show that the differential of the period map is given by multiplication. The relevant
component of the infinitesimal variation is encoded by a bilinear map
$$\mu: (I/J)_d \times (R/J)_t \to (R/J)_{t+d},$$ 
where $t=\left(\left\lfloor\frac{n}{d}\right\rfloor+1\right)d-n-1.$ The idea is that, given the data of the multiplication map $\mu$ (as abstract vector spaces), we shall recover the polynomial $f$ up to projective equivalence.

The reconstruction rests on two algebraic ingredients. The first is a nodal substitute for Macaulay duality. In contrast with the smooth case, the Jacobian ring $R/J$ is no longer Artinian Gorenstein. Nevertheless, if $\sigma=(n+1)(d-2)$, using a residual-intersection duality of Eisenbud--Ulrich \cite{EU:Duality-socle} we have perfect multiplication pairings $(I/J)_a\times (I/J)_{\sigma-a}\to (I^2/IJ)_\sigma\simeq \CC$. In particular, the multiplication map $(I/J)_a\times (R/J)_b\to (I/J)_{a+b}$ is non-degenerate in each factor under certain numerical conditions on $a$ and $b$ (see Corollary \ref{cor: macaulay} and Theorem \ref{thm:  macaulayside2}).

The second ingredient consists of two nodal versions of the symmetrizer lemma (see Theorems \ref{thm: nodalsym} and \ref{thm: nodalsym-swapped}) motivated by the symmetrizer lemma of Donagi and Green in the smooth case \cite{DG:Symmetrizer-new-proof}. These allow us to recover lower graded pieces, together with their multiplication maps and determine both the position of the node and the polynomial structure on $R$. We note that the recovery of the ambient polynomial structure is considerably more delicate in the nodal setting. Indeed, the multiplication maps often initially recover the polynomial structure only on the ideal $I$, rather than on the entire ring $R$. One must then extend this partial structure to $R$ by recovering the missing direction. The recovered multiplication maps then determine the natural quotient $I_{d}\to (I/J)_{d}$. Its kernel is $J_{d}$, from which we recover $J$ up to a linear change of coordinates. Finally, once the Jacobian ideal $J$ is known, we recover $f$ up to a nonzero scalar using Wang's theorem \cite{Wang:determined-by-Jacobian} when $d>3$ and a direct calculation when $d=3$ (Proposition \ref{prop:recover-cubic}).

\textbf{Acknowledgements.} The authors would like to thank Mircea Musta\c{t}\u{a} and Mihnea Popa for helpful discussions. We also thank Sung Gi Park and Mirko Mauri for comments on the manuscript, and the latter also for answering some questions regarding the Baily--Borel compactification.

\textbf{AI disclosure.} Generative AI (ChatGPT)
was used for writing Macaulay2 code for testing whether certain pairings given by multiplication maps were perfect in low degree cases for experimental purposes, for editorial assistance in preparing and auditing this manuscript, and for reference search. All mathematical content was developed by the authors, who take full responsibility for the content and correctness of the paper.

\section{Periods of hypersurfaces via Hodge ideals}\label{sect: Hodge str}
In this section, we summarize the results in \cite{Dimca-saito:rational-integral1, DSW:A-generalizationII, Wotzlaw:thesis} computing the Hodge structure on the singular cohomology of hypersurfaces in $\PP^{n}$, refining the calculation of Carlson and Griffiths \cite{Carlson-Griffiths:infinitesimal}. Then we specialize this result to calculate the intersection cohomology of nodal hypersurfaces as well. We use the language of Hodge ideals \cite{MP:Hodge-ideals}, which perfectly aligns with the calculations in this setting. We refer to \cite{saito1988modulesdeHodge, saito1990mixedHodgemodules} for a general discussion on mixed Hodge modules and \cite{MP:Hodge-ideals} for relevant parts of the theory in this text.

\subsection{Singular cohomology of hypersurfaces}
Let $X \subset \PP^{n} =Y$ be a hypersurface of degree $d$ with the open inclusion $j \colon U = Y \setminus X \to Y$ and the closed immersion $i \colon X \hookrightarrow Y$. The standard long exact sequence for the triple $(Y, X, U)$ gives
$$\overline{H}^{n-1+i}(X, \QQ) \simeq \widetilde{H}^{n-i}(U, \QQ)^{\vee} (-n).$$
 $\widetilde{H}^{n-i}(U, \QQ)$ is the reduced cohomology of $U$ and $\overline{H}^{n-1+i}(X, \QQ) \coloneqq H^{n-1+i}(X, \QQ) / h^{(n-1+i)/2}$ is the singular cohomology of $X$ modulo the product of the hyperplane class $h$. If $n -1+ i$ is odd, this is just the usual singular cohomology of $X$. Hence, for calculating the singular cohomology of $X$, it suffices to calculate that of the open locus $U$.

Indeed, the sheafified version of this isomorphism comes from the short exact sequence of Hodge modules
$$ 0 \to \QQ_{Y}^{H}[n] \to j\lsta \QQ_{U}^{H}[n] \to i\lsta i^{!} \QQ_{Y}^{H}[n+1] \to 0.$$
Note that we can identify $i\lsta i^{!} \QQ_{Y}^{H}[n+1]$ with $i\lsta \DD(\QQ_{X}^{H}[n-1])(-n)$.

The underlying (left) $\mathcal{D}_{Y}$-module of $\QQ_{Y}^{H}[n]$ is $\cO_{Y}$ and the one for $j\lsta \QQ_{U}^{H}[n]$ is the localization $\cO_{Y}(\ast X)$. The Hodge module structure on $\cO_{Y}(\ast X)$ gives the Hodge filtration by coherent sheaves, and it is contained in the pole order filtration:
$$ F_{k} \cO_{Y}(\ast X) \subset \cO_{Y}((k+1)X).$$
The difference between these two filtrations gives interesting invariants of singularities of the hypersurface $X$. In particular, this can be measured by a coherent ideal sheaf
$$ F_{k} \cO_{Y}(\ast X) = \mathcal{I}_{k}(X) \cdot \cO_{Y}((k+1)X).$$
This is the definition of Hodge ideals in \cite{MP:Hodge-ideals}.

We denote by
$$ I_{(k)}(X) := \bigoplus_{m \geq 0} H^{0}(Y, \mathcal{I}_{k}(X)(m)) \subset R = \CC[x_{0},\ldots, x_{n}],$$
the polynomials that vanish along the Hodge ideals.

The singular cohomology of $U$ can be computed via the push-forward of $j\lsta \QQ_{U}^{H}[n]$ to a point. This can be obtained as the de Rham cohomology of the underlying $\mathcal{D}_{Y}$-module:
$$ H^{n-i}(U) \simeq \HH^{-i} \Big( \cO_{Y}(\ast X) \xrightarrow{\nabla} \Omega_{Y}^{1} \otimes \cO_{Y}(\ast X) \xrightarrow{\nabla} \ldots \xrightarrow{\nabla} \Omega_{Y}^{n} \otimes \cO_{Y}(\ast X) \Big),$$
where the complex on the right sits in cohomological degrees $-n, \ldots, 0$. The Hodge filtration on the singular cohomology can be computed using the Hodge filtration on the Hodge module:
$$ F_{-p}H^{n-i}(U) \simeq \HH^{-i}\Big( F_{-p} \cO_{Y}(\ast X) \to \Omega_{Y}^{1} \otimes F_{-p+1} \cO_{Y}(\ast X) \to \ldots \to \Omega_{Y}^{n} \otimes F_{-p+n} \cO_{Y}(\ast X) \Big).$$
Note that we have a natural inclusion of the complexes on the right hand side, and Saito's strictness theorem tells us that the induced maps on hypercohomology are injections. Additionally, by \cite[Proposition 2.2]{Dimca-saito:rational-integral1}, we have $H^{k}(Y ,F_{i} \cO_{Y}(\ast X) \otimes \Omega_{Y}^{j}) = 0$ for all $i, j$ and $k > 0$. Therefore, the hypercohomology of the complex above is isomorphic to the cohomology of global sections:
\begin{align*}
   & F_{-p}H^{n-i}(U) \\ & \simeq \cH^{-i}\Big(\Gamma(Y, F_{-p} \cO_{Y}(\ast X)) \to \Gamma(Y, \Omega_{Y}^{1} \otimes F_{-p+1} \cO_{Y}(\ast X)) \to \ldots \to \Gamma(Y, \Omega_{Y}^{n} \otimes F_{-p+n} \cO_{Y}(\ast X)) \Big). 
\end{align*}
The descriptions of the global sections in terms of Hodge ideals yield a formula for the primitive middle cohomology of the hypersurface.

\begin{prop} \label{prop:Griffiths-calculation-middle cohomology}
Let $X \subset Y = \PP^{n}$ be a degree $d$ hypersurface given by a homogeneous polynomial $f$.
We have the following identification of the graded pieces of the middle cohomology of $X$ in terms of the Hodge ideals:
\begin{align*}
& \left( \gr_{F}^{n-p} H_{\mathrm{prim}}^{n-1}(X)\right)^{\vee} \simeq \gr_{F}^{p} H^{n}(U)\\
 & \simeq \frac{I_{(n-p)}(X)_{d(n-p+1)-n-1}}{\Big\langle f \partial_{i} h - (n-p)h \partial_{i} f : h \in I_{(n-p-1)}(X)_{d(n-p)-n}, 0 \leq i \leq n \Big\rangle + f \cdot I_{(n-p-1)}(X)_{d(n-p)-n-1}}.  
    \end{align*}
\end{prop}

\begin{proof}
Note that we have
$$ F_{-p}H^{n}(U) \simeq \mathrm{coker} \left( \Gamma(Y, \Omega_{Y}^{n-1} \otimes F_{-p+n-1}\cO_{Y}(\ast X)) \xrightarrow{\delta} \Gamma(Y, \Omega_{Y}^{n} \otimes F_{-p+n} \cO_{Y}(\ast X))\right).$$
We describe the global sections of the source and the target of the map $\delta$. Let $\xi = x_{0}\partial_{0} + \ldots + x_{n} \partial_{n}$ be the Euler vector field. We have
$$ \Gamma(Y, \Omega_{Y}^{n} \otimes F_{-p+n}\cO_{Y}(\ast X)) = \left\{ \frac{g}{f^{n-p+1}}i_{\xi}(dx_{0} \wedge \cdots \wedge dx_{n}) : g \in I_{(n-p)}(X)_{d(n-p+1)-n-1} \right\},$$
whose elements are viewed as  $\CC\sta$-invariant differential forms on $\CC^{n+1}\setminus \{0\}$.
Similarly, we see that the source $\Gamma(Y, \Omega_{Y}^{n-1} \otimes F_{-p+n-1}\cO_{Y}(\ast X))$ is spanned by
$$ \frac{h}{f^{n-p}} i_{\xi}(dx_{0} \wedge \cdots \wedge \widehat{dx_{i}} \wedge \cdots \wedge dx_{n}), \qquad h \in I_{(n-p-1)}(X)_{d(n-p)-n}.$$
With these identifications and using Cartan's magic formula $di_{\xi} + i_{\xi} d = \mathcal{L}_{\xi}$, the image of the map $\delta$ is
$$ \mathrm{im} \delta = \Big\langle f \partial_{i} h - (n-p)h \partial_{i} f : h \in I_{(n-p-1)}(X)_{d(n-p)-n}, 0 \leq i \leq n \Big\rangle \subset I_{(n-p)}(X)_{d(n-p+1)-n-1}.$$
One sees that the description of the Hodge-graded pieces of $H^{n}(U)$ follows.
\end{proof}

\begin{rema}
We remark that the other degrees of the singular cohomology of $X$ can be described in a similar manner, but we refrain from stating it since the formulations are slightly more complicated, involving the kernels of the differential maps.
\end{rema}

\subsection{The case of nodal hypersurfaces}
We specialize to the case when the hypersurface $X$ has only one node.

\begin{prop} \label{prop:intersection-cohomology}
Let $X \subset \PP^{n} = Y$ be a hypersurface of degree $d$ having exactly one node. Let $f$ be the homogeneous polynomial of degree $d$ defining $X$. If $R = \CC[x_{0},\ldots, x_{n}]$, $I$ is the ideal of the node, and $J = \langle \de_{0} f, \ldots, \de_{n} f \rangle$ is the Jacobian ideal of the hypersurface, we have a canonical identification between the graded pieces of the middle primitive intersection cohomology of $X$ and certain pieces of the Jacobian algebra. If $n = 2k + 1$ is odd, then
$$ \gr_{F}^{p} \IH^{n-1}_{\prim}(X) \simeq (I^{k-p+1} / I^{k-p} J)_{(2k+1-p)d - 2k - 2}.$$
If $n = 2k + 2$ is even, then
$$ \gr_{F}^{p} \IH_{\prim}^{n-1}(X) \simeq \begin{cases} (I^{k-p+1} / I^{k-p}J)_{(2k+2-p)d - 2k - 3} & p \neq k+ 1 \\ (I/J)_{(k+1)d - 2k - 3} & p = k+1 \end{cases}.$$
We use the convention that $I^{\ell}  = R$ if $\ell \leq 0$.
\end{prop}

We point out a small mistake in \cite{Wotzlaw:thesis}. We note that our formula agrees with \cite[Proposition 5.1.7]{Wotzlaw:thesis} except when $n=2k+1$ and $p=k+1$, where we obtain $(R/J)_{kd-2k-2}$ instead of $(I/J)_{kd-2k-2}.$

\begin{proof}
If $n = 2k+1$ is odd, $X$ is a rational homology manifold and we get $H^{n}(U, \QQ) \simeq H^{n-1}_{\prim}(X, \QQ)(-1) \simeq \IH^{n-1}_{\prim}(X, \QQ) (-1)$. Since $X$ has nodal singularities, we have
$$F_{\ell}\cO_{Y}(\ast X) =  \fm_{x}^{\ell - k + 1} \cO_{Y}((\ell + 1) X)$$
for all $\ell \geq 0$, and $F_{\ell} \cO_{Y}(\ast X) = 0$ for $\ell < 0$, where $x \in X$ is the nodal point (see \cite{MP:Hodge-ideals}*{Example 20.10}). We use the convention that $\fm_{x}^{\ell - k + 1} = \cO_{Y}$ if $\ell < k - 1$. Therefore, we have
$$ \im \delta = \Big\langle f \de_{i} h - (n-p)h \de_{i} f : h \in (I^{k-p+1})_{d(n-p)-n}, 0 \leq i \leq n \Big\rangle \subset (I^{k-p+2})_{d(n-p+1)-n-1},$$
where $\im \delta$ is the image of the map $\delta$ used in the proof of Proposition \ref{prop:Griffiths-calculation-middle cohomology}. Therefore,
$$ \gr_{-p}^{F}H^{n}(U, \CC) = \gr_{F}^{p} H^{n}(U,\CC) \simeq \frac{(I^{k-p+2})_{d(n-p+1)-n-1}}{\im \delta + f \cdot (I^{k-p+1})_{d(n-p)-n-1}}.$$
A subtle linear algebra argument in \cite{DSW:A-generalizationII}*{\S4.3} shows that the quotient above is isomorphic to $(I^{k-p+2})_{d(n-p+1)-n-1}/(I^{k-p+1}J)_{d(n-p+1)-n-1}$. This shows the case when $n = 2k+1$ is odd, since $H^{n}(U, \QQ) \simeq \IH^{n-1}_{\prim}(X)(-1)$ by shifting the Hodge filtration.

If $n = 2k+2$ is even, $X$ is no longer a rational homology manifold, and the object $\QQ_{X}^{H}[n-1]$ fits into the following exact sequence:
$$ 0 \to \iota_{x\ast}\QQ_{x}^{H}(-k) \to \QQ_{X}^{H}[n-1] \to \IC_{X}^{H} \to 0.$$
Again, $\iota_{x} \colon \{x\} \hookrightarrow X$ is the embedding of the nodal point. 

The standard localization triangle for $j:U=Y\setminus X\hookrightarrow Y$ is
$$j_!\QQ_U^H[n] \longrightarrow \QQ_Y^H[n] \longrightarrow i_*\QQ_X^H[n] \xrightarrow{+1}. $$
Applying Verdier duality, and twisting by $(-n)$, gives
$$ 0 \to \QQ_{Y}^{H}[n] \to j\lsta \QQ_{U}^{H}[n] \to \DD \left( \QQ_{X}^{H}[n-1] \right)(-n) \to 0.$$
Let $\cM = j_{\ast} \QQ_{U}^{H}[n]$. From this we get 
$$ 0 \to \IC_{X}^{H}(-1) \to \cM / \QQ_{Y}^{H}[n] \to \QQ_{x}^{H}(-k-2) \to 0.$$
Taking cohomology, we get a long exact sequence
$$ 0 \to \IH^{n-1}(X)(-1) \to H^{n-1}(X)\dual (-n) \xrightarrow{\gamma} \QQ^{H}(-k-2) \to \cdots.$$
We shall show that the last map $\gamma$ is non-zero, and therefore the long exact sequence breaks down to a short exact sequence. This induces a short exact sequence on the primitive cohomologies as well:
$$ 0 \to \IH_{\prim}^{n-1}(X)(-1) \to H^{n}(U) \to \QQ^{H}(-k-2) \to 0.$$
If $p \neq k+1$, then $\gr_{F}^{p} \IH^{n-1}(X) \simeq \gr_{F}^{p+1} H^{n}(U)$, and the calculation can be carried out similarly, noting the slight change in the Hodge filtration on $\cM$:
$$ F_{\ell} \cM = \fm_{x}^{\ell - k} \cO_{Y}((\ell + 1)X)$$
for $\ell \geq 0$ and zero otherwise. We show that $\gamma$ is non-zero by showing that the global cohomology induced by the composition map
$$ \cM \to \cM/\QQ_{Y}^{H}[n] \to \iota_{x \ast}\QQ_{x}^{H}(-k-2)$$
is non-zero. Note that $F_{2k+2 - k-2} (\iota_{x\ast} \QQ_{x}^{H}(-k-2)) = \cO_{x}$ due to the shift of the Hodge filtration by a closed embedding. This shows that
$$ F_{k} \cM \simeq \cO_{Y}((k+1)X) \to F_{k} \iota_{x\ast} \QQ_{x}^{H}(-k-2) = \cO_{x}$$
is the evaluation map (up to a constant). Therefore, $\gr_{F}^{k+1} \IH^{n-1}_{\prim}(X)$ can be identified with the kernel of the evaluation map
$$ \mathrm{ev}_{x} \colon \gr_{-k-2}^{F} H^{n}(U) \simeq (R/J)_{(k+1)d - 2k-3} \to \CC,$$
which is $(I/J)_{(k+1)d - 2k-3}$.
\end{proof}

\iffalse
The result:

The convention is that $I^i=R$ for $i\leq 0.$ If $n=2k+1$ with $k\geq 1$ i.e. if $X$ is even dimensional then 
$$\Gr^pH^{n-1}_{\prim}(X)=(I^{k-p+1}/I^{k-p}J)_{(2k-p+1)d-2k-2}.$$

If $n=2k+2$ with $k\geq 1$ i.e. if $X$ is odd dimensional $$\Gr^pH^{n-1}_{\prim}(X)=\begin{cases}
\left(I^{k-p+1}/I^{k-p}J\right)_{(2k+2-p)d-2k-3},
& p\neq k+1, \\[0.8em]
\left(I/J\right)_{(k+1)d-2k-3},
& p=k+1.
\end{cases}.$$ 
\fi

\subsection{Infinitesimal structure of the period map}

In the previous subsection, we showed that the graded pieces of the intersection cohomology can be described in terms of the ideals $I$ and $J$. Let $X$ be a general one-nodal hypersurface in $\PP^{n}$ of degree $d$, defined by a polynomial $f$. Deformation of the polynomial yields a deformation of the hypersurface $X$. This gives a canonical identification of the first-order deformations:
$$ (R/J)_{d}  \simeq T_{[X]}\cM_{n,d}.$$
Among those, the directions preserving the node are exactly $(I/J)_{d}$:
$$ (I/J)_{d} \simeq T_{[X]} (\cM_{n,d}^{\text{1-node}}).$$
We show that the differential of the period map is defined by the multiplication map up to a universal constant:

\begin{prop} \label{prop:infinitesimal-period-map-multiplication}
Under the identification of the Hodge pieces $\IH_{\prim}^{p,q}(X)$ as in Proposition \ref{prop:intersection-cohomology} and the identification $(I/J)_{d} \simeq T_{[X]}\cM_{n,d}^{\textnormal{1-node}}$ as above, the differential of the period map 
$$d\cP_{p} \colon (I/J)_{d} \to \Hom (\IH_{\prim}^{p,q}(X), \IH_{\prim}^{p-1, q+1}(X))$$
is the multiplication map up to a universal constant.
\end{prop}

\begin{proof}
This essentially follows from the discussion in the previous section, in a relative setting. It is enough to consider a family of one-nodal hypersurfaces $\pi \colon \cX \to T$ over an affine curve $T$, given by the equations $\{ f_{t} \}_{t \in T}$ varying algebraically. We also assume without loss of generality that the locus of the node is fixed. We let $\pi_{\cY} \colon \cY = \PP_{T}^{n} \to T$ and $\cU = \cY \setminus \cX$ with $j \colon \cU \to \cY$. Since $\cX \to T$ is an equisingular family, $\cE \coloneqq \cH^{0} (\pi_{\cY \ast} \circ j\lsta \QQ_{\cU}^{H}[n+1])$ is a variation of mixed Hodge structure parametrizing $H^{n}(U_{t}, \QQ)$ for $t \in T$, where $U_{t}$ is the fiber of $\cU \to T$. If $n$ is odd, this is the VHS associated to the middle intersection cohomology of the fibers $X_{t}$, up to a Tate twist. If $n$ is even, the VHS parametrizing the middle intersection cohomology is a sub-VHS of $\cE$. Therefore, it is enough to prove the assertion for $\cE$, where the individual cohomology $\gr_{F}^{p}H^{n}(U)$ has a description in terms of the ideal of the node $I_{t}$ and the Jacobian ideals $J_{t}$.

Similar to the situation in Proposition \ref{prop:intersection-cohomology}, $\cE$ and its Hodge filtration can be calculated directly using the relative de Rham cohomology and the Hodge filtration on it:
\begin{align*}
    \cE & = \coker \left( \pi_{\cY\ast}  \cO_{\cY}(\ast X) \otimes \Omega_{\cY/T}^{n-1} \to \pi_{\cY\ast} \cO_{\cY}(\ast \cX) \otimes \Omega_{\cY/T}^{n} \right), \\
    F_{-p}\cE & = \coker \left( \pi_{\cY\ast} F_{-p+n-1} \cO_{\cY}(\ast X) \otimes \Omega_{\cY/T}^{n-1} \to \pi_{\cY\ast} F_{-p+n} \cO_{\cY}(\ast \cX) \otimes \Omega_{\cY/T}^{n} \right).
\end{align*}
Therefore, a local section of $F_{-p}\cE$ can be represented by
$$ \frac{g(x_{0},\ldots, x_{n}; t)}{f_{t}^{n-p+1}} \cdot [i_{\xi} dx_{0} \wedge \cdots \wedge dx_{n}],$$
where $g$ is some polynomial in $x_{0},\ldots, x_{n}$ of degree $d(n-p+1)-n-1$ with coefficients in $\cO_{T}$. In order to compute the differential of the period map, we apply $\de_{t}$ to this section and observe where it lands on $F_{-p+1}\cE$. Note that
\begin{align*}
    & \de_{t} \Big( \frac{g(x_{0},\ldots, x_{n}; t)}{f_{t}^{n-p+1}} \cdot [i_{\xi} dx_{0} \wedge \cdots \wedge dx_{n}] \Big) \\
    & = - (n-p+1) \frac{\de_{t} f \cdot g }{f_{t}^{n-p+2}}  \cdot [i_{\xi} dx_{0} \wedge \cdots \wedge dx_{n}] + \underbrace{\frac{\de_{t} g}{f_{t}^{n-p+1}} \cdot [i_{\xi} dx_{0} \wedge \cdots \wedge dx_{n}]}_{\in F_{-p}\cE}.
\end{align*}
The Kodaira--Spencer map of this family sends $\de_{t}$ to $\de_{t} f \in (I/J)_{d}$. Therefore, the differential of the period map is given (up to a universal constant) by the multiplication map.
\end{proof}

\section{Nodal analogue of Macaulay duality}

In this section, we prove a nodal analogue of Macaulay duality obtaining a perfect-pairing result for the graded pieces of $I/J$. We then use this pairing to establish the non-degeneracy of several multiplication maps used in the nodal symmetrizer lemmas and the reconstruction argument.

Let $X=V(f)\subset \PP^n$ with $n\geq 3$ and let $f\in R=\CC[w,x_1,\ldots ,x_{n}]$ be a homogeneous polynomial of degree $d\geq 3$ defining a hypersurface with one node. We assume for convenience that the node is at $[1:0:\ldots:0 ]$ and let $\mathfrak{m}=(w,x_1,\ldots, x_{n})$ be the irrelevant ideal. Also denote by $I=(x_1,\ldots, x_{n})$ the ideal of the node and by $J$ the Jacobian ideal of $f.$ Set $\sigma=(d-2)(n+1).$
\begin{theo}\label{thm: dualitynode}

The multiplication map $(I/J)_a \times (I/J)_b\to (I^2/IJ)_{a+b}\cong \CC$ is a perfect pairing for all $a,b> 0$ with $a+b=\sigma.$
\end{theo}
\begin{proof}
Note first that since there is only one singular point we have $\sqrt J=I(V(J))=I.$ Let $K=(J:I)$. We claim that $\sqrt{K}=\mathfrak{m}.$ Suppose by contradiction that $K$ is contained in some prime ideal $P\neq \mathfrak{m}.$ Then note $P$ must contain $I.$ Indeed, since $J\subseteq K$, the containment $K\subseteq P$ implies $J\subseteq P$. Hence $\sqrt J=I\subseteq P$.

Therefore, $I \subset P.$ If $P\neq \mathfrak{m}$ we have $w\notin P$ and so $w$ is a unit in $R_P.$ Since the node is at $[1:0:\cdots:0]$ we may write $f=w^{d-2}q(x_1,\dots,x_n)+\text{(terms of order }\ge 3 \text{ in } x_1,\dots,x_n)$, where $q$ is a non-degenerate quadratic form. Hence, since $q$ is non-degenerate we have $f_{x_i}\equiv w^{d-2}\frac{\partial q}{\partial x_i} \pmod{I^2}$ and since $w$ is a unit  \(f_{x_1},\dots,f_{x_{n}}\) generate $I_P/I_P^2.$ In other words, $I_P=J_P+I_P^2.$ Since $I$ is contained in $P$ we obtain $I_P=J_P+ (PR_P)I_P.$ By Nakayama's lemma, $J_P=I_P$ and so  $K_P=R_P$ which contradicts $K\subset P.$ We conclude $\sqrt{K}=\mathfrak{m}.$

Now note that $\sqrt{K}=\mathfrak{m}$ implies $\text{Supp}(I/J)=V(\Ann_R(I/J))=V(K)=\{\mathfrak{m}\}.$ We will apply the results of Eisenbud--Ulrich \cite{EU:Duality-socle} upon localization at $\mathfrak{m}$. Set $A=R_{\mathfrak m}$. After localizing, we write $\mathcal I=IA$, $\mathcal J=JA$, and $\mathcal K=\mathcal J:\mathcal I$. Recall in the notation of Eisenbud--Ulrich that $\mathcal K$ is an $s$-residual intersection of $\mathcal I$ if $\mathcal I$ has codimension $g\leq s$, if $\mathcal J\subset \mathcal I$ is generated by $s$ elements, and if $\mathcal K=\mathcal J:\mathcal I$ is proper with $\text{ht}(\mathcal K)\ge s$. We set $q=s-g$. In our situation, $\mathcal I=(x_1,\dots,x_n)A$, so $g=\text{ht}(\mathcal I)=n$.
The ideal $\mathcal J$ is generated by the $n+1$ partial derivatives of $f$, so $s=n+1$. Hence $q=s-g=1$. Recall that in our node calculation we found $\sqrt{\mathcal K}=\mathfrak m A$. Thus $\text{ht}(\mathcal K)=n+1=s$, so $\mathcal K$ is an $(n+1)$-residual intersection of $\mathcal I$.

Since $\mathcal I$ is a complete intersection, the hypotheses of
Eisenbud--Ulrich \cite[Theorem 2.2]{EU:Duality-socle} hold. This gives a perfect pairing $\mathcal I/\mathcal J \times \mathcal I/\mathcal J \to \mathcal I^2/\mathcal I\mathcal J$ by multiplication. Now $\mathcal I/\mathcal J=IA/JA\cong (I/J)_{\mathfrak m} \cong I/J,$ and, similarly, $\mathcal I^2/\mathcal I\mathcal J\cong I^2/IJ$. Thus $I/J \times I/J \to I^2/IJ$ is a perfect pairing.

Since $K(I^2/IJ)=0$ we have $I^2/IJ$ is an $R/K$-module.
Now recall $\sqrt K=\mathfrak m$ and so $R/K$ is a quotient of $R/\mathfrak{m}^N$ for some $N$ large enough, which implies $R/K$ is Artinian. Hence, the module $I^2/IJ$ is finite graded over the Artinian graded ring $R/K$. By Eisenbud--Ulrich \cite[Theorem 7.10]{EU:Duality-socle}, the Jacobian determinant of the generators of $J$ lies in $I^2$ and its image generates $\text{soc}(I^2/IJ).$ Also, the graded discussion after \cite[Theorem 7.8]{EU:Duality-socle} gives the socle is concentrated in degree $(n+1)(d-2).$ Since $I^2/IJ$ is finite graded, its top nonzero graded piece is contained in the socle, so the top degree is $\sigma= (n+1)(d-2).$ Hence $(I^2/IJ)_\sigma=\text{soc}(I^2/IJ)_\sigma\cong \CC.$

Since the full multiplication pairing is perfect, for any nonzero homogeneous $x\in (I/J)_a$, multiplication by $x$ cannot be 0.
Hence, the image $x(I/J)\subset I^2/IJ$ is a nonzero submodule, so it must meet the socle nontrivially. Since $\text{soc}(I^2/IJ)=(I^2/IJ)_\sigma$, there is $y\in I/J$ with $0\neq xy\in (I^2/IJ)_\sigma$. By homogeneity, only the component $y_{\sigma-a}\in (I/J)_{\sigma-a}$ can contribute to degree $\sigma$. Therefore, the multiplication map gives perfect pairings
$(I/J)_a \times (I/J)_{b} \to (I^2/IJ)_{a+b=\sigma} \cong \CC$,
where $\sigma=(d-2)(n+1)$.
\end{proof}

\begin{rema}\label{rema: dualityknodes}
Theorem \ref{thm: dualitynode} extends in the same way to hypersurfaces with arbitrarily many nodes, where $I$ is the ideal of the nodes and $J$ the Jacobian ideal. More generally, suppose $X$ has isolated singularities and set $I=J^{\mathrm{sat}}$. If the singular scheme $\Proj(R/I)$ is a local complete intersection in $\PP^n$, then multiplication induces perfect pairings
$$(I/J)_a \times (I/J)_{\sigma-a} \longrightarrow (I^2/IJ)_\sigma \simeq \CC.$$ Indeed, $R/I$ is Cohen--Macaulay of dimension one, and the required residual-intersection hypotheses hold so one can again apply the results of Eisenbud--Ulrich. For arbitrary isolated singularities, the graded module self-duality
$$(J^{\mathrm{sat}}/J)_a \simeq (J^{\mathrm{sat}}/J)_{\sigma-a}^{\vee}
$$ still holds by \cite[Theorem 3.2 and Theorem 3.4]{Sernesi:local-coh}. Note, however, that this does not say the above duality comes by multiplication into $I^2/IJ$.
\end{rema}

\begin{coro}\label{cor: macaulay}
The multiplication map $(I/J)_a \times (R/J)_b\to (I/J)_{a+b}$ is non-degenerate in the first term for all $a,b> 0$ with $a+b<\sigma.$    
\end{coro}

\begin{proof}
Suppose by contradiction there is a non-zero $\overline{\alpha}\in (I/J)_a$ such that $\overline{\alpha}\overline{\beta}=0$ in $(I/J)_{a+b}$ for all $\overline{\beta}\in (R/J)_b.$ Now, by Theorem \ref{thm: dualitynode}, there exists some element $\overline{\gamma} \in (I/J)_{\sigma-a}$ such that $\overline{\alpha}\overline{\gamma}\neq0 \in (I^2/IJ)_{\sigma}.$ Pick $\gamma$ its representative in $I_{\sigma-a}$ and write $\gamma=\sum\limits_i \beta_i \eta_i$ with $\beta_i\in R_b$ and $\eta_i\in I_{\sigma-b-a}.$ Recall by our assumption $\overline{\alpha}\overline{\beta_i}=0$ in $(I/J)_{a+b}$ for all $\overline{\beta_i}\in (R/J)_b$ which implies that $\alpha\beta_i\in J$ and so $\alpha\gamma=\sum\limits_i\alpha\beta_i\eta_i\in IJ.$ Hence $ \overline{\alpha}\overline{\gamma}=0$ in $(I^2/IJ)_{\sigma}$ which is a contradiction.
\end{proof}
    
\begin{rema}
Note that the strict inequality  $a+b<\sigma$ is essential as $(I/J)_\sigma=0$.
\end{rema}

Using the result of \cite{Dimca-syzygy}, we prove a general version of Corollary \ref{cor: macaulay} in the presence of multiple nodes, in a slightly more restrictive numerical range of the degrees.

\begin{prop}\label{rema: nondegknodes}
Let $X \subset \PP^{n}$ be a hypersurface of degree $d$ with (possibly multiple) nodes with $d > 2$. Let $I \subset R$ be the ideal of the nodes. The multiplication map $(I/J)_{a} \times (R/J)_{b} \to (I/J)_{a+b}$ is non-degenerate in the first term for all $a , b > 0$ with $a + b < \frac{(n+2)(d-2)}{2}$.
\end{prop}

\begin{proof}
By Remark \ref{rema: dualityknodes} the same duality $(I/J)_{a} \simeq (I/J)_{\sigma - a}\dual$ holds. We claim that $I_{\sigma-a}=R_b \cdot I_{\sigma-a-b}$, which is the factorization needed in the proof of the corollary. Set $k= \sigma-a-b$ and note that  $k> \frac{n(d-2)}{2}.$

Let $\mathcal{I}_{Z}$ be the ideal sheaf of the nodes and note that the claim follows once we have that $\mathcal I_Z$ is $k$-regular in the sense of Castelnuovo--Mumford. We refer to \cite{PositivityI:lazarsfeld}*{\S1.8} for discussions on Castelnuovo--Mumford regularity. Indeed, this would imply that $$H^0(\mathcal I_Z(k))\otimes H^0(\mathcal O_{\PP^n}(m))\twoheadrightarrow H^0(\mathcal I_Z(m+k))$$ is surjective for any integer $m\geq 0$ and so $R_b\cdot I_k=I_{b+k}.$

We are now left to show that $H^i(\mathcal I_Z(k-i))=0$ for all $i>0$. We have $H^i(\mathcal I_Z(k-i))=H^i(\mathcal O_{\PP^n} (k-i))=0$ for $i \geq 2$ since $Z$ is zero-dimensional. The dimension of $H^1(\mathcal I_Z(k-1))$ is computed by Dimca \cite[(5.2)]{Dimca-syzygy} in terms of the dimension of the cohomology of the Koszul complex of the partial derivatives of the defining equation of the hypersurface. Then the vanishing results for this cohomology \cite[Theorem 1.1 and Theorem 1.2]{Dimca-syzygy} show $H^1(\mathcal I_Z(k-1))=0$ if $k> \frac{n(d-2)}{2}$ (which holds by our assumptions on $a$ and $b$) and so $\mathcal I_Z$ is $k$-regular.
\end{proof}

Before proving non-degeneracy in the other term we establish the following lemma which will be used throughout the paper.

\begin{lemm}\label{lemm: colon-low-degree}

Recall that $\sigma=(n+1)(d-2)$. For every integer $r\geq 1$, the equality $(J:I^r)_b=J_b$ holds for every $b\geq 0$ such that $b+r-1<\sigma-d+2$. In particular, we have 
$(J:I)_b=0$ for every $b<d-1.$ 
\end{lemm}

\begin{proof}
Choose an $n\times(n+1)$ matrix $\Phi$ such that $(f_w,f_{x_1},\ldots,f_{x_n})=(x_1,\ldots,x_n)\Phi.$ Every entry of $\Phi$ is homogeneous of degree $d-2$.

As we saw in the proof of Theorem \ref{thm: dualitynode}, we have $\sqrt{J:I}=\mathfrak m.$ Thus $J:I$ is an $(n+1)$-residual intersection of the complete intersection $I=(x_1,\ldots,x_n)$. By a
residual-intersection formula (see \cite[Theorem 5.9(i)]{ulrich1988residual})
we have $J:I=J+I_n(\Phi),$ where $I_n(\Phi)$ is the ideal generated by the $n\times n$ minors of $\Phi$.

To prove the case $r=1,$ note the ideal $J$ is generated in degree $d-1$, while $I_n(\Phi)$ is generated in degree $n(d-2)=\sigma-d+2.$ It follows that $(J:I)_q=J_q$ for every $q<\sigma-d+2$. This in particular shows that $(J: I)_{b} = J_{b} = 0$ for $b < d-1$.

We now argue by induction on $r$. The case $r=1$ was treated above. Suppose that $r\geq2$, and let $g\in(J:I^r)_b$ be homogeneous with $b+r-1<\sigma-d+2$. For every $i=1,\ldots,n$, we have $(gx_i)I^{r-1}\subseteq J$, and therefore $gx_i\in(J:I^{r-1})_{b+1}$. Since $(b+1)+(r-1)-1=b+r-1<\sigma-d+2$, the induction hypothesis gives $gx_i\in J$ for every $i$. Hence $gI\subseteq J$, so $g\in J:I$. Since $b<\sigma-d+2$, the preceding equality gives $g\in J_b$. Therefore $(J:I^r)_b\subseteq J_b$. The reverse inclusion follows from $J\subseteq (J:I^r)$, and hence $(J:I^r)_b=J_b$.
\end{proof}

\begin{theo}\label{thm:  macaulayside2}
The multiplication map $(R/J)_b \times (I/J)_a\to (I/J)_{a+b}$ is non-degenerate in the first term for all $a,b> 0$ with $a+b<\sigma$ and $b<\sigma-d+2.$    
\end{theo}
\begin{proof}
Suppose that there exists $\overline\alpha\in (R/J)_b$ which satisfies
$\overline\alpha(I/J)_a=0$ in $(I/J)_{a+b}.$ Pick a representative $\alpha$ of $\overline{\alpha}$ in $R_{b}$. Then we have $\alpha I_a\subset J_{a+b}.$ We wish to show that $\overline\alpha=0$.

First note that $\alpha I_1\subseteq J.$ Otherwise, suppose by contradiction there exists $\ell\in I_1$ with $\overline{\alpha \ell}\neq 0$ in $(I/J)_{b+1}.$ By the duality in Theorem \ref{thm: dualitynode}, we know there exists $\overline\gamma\in (I/J)_{\sigma-b-1}$ such that $\overline{\alpha \ell \gamma} \neq 0$ in $(I^2/IJ)_{\sigma}.$ But this is a contradiction since $I_{\sigma-b-1}=R_{a-1}I_{\sigma-b-a}$ and $\alpha I_a\subset J_{a+b}$ imply $\alpha \ell \gamma\in JI.$ Indeed, we may write $\gamma=\sum_i p_iq_i$ with $p_i\in R_{a-1}$ and $q_i\in I_{\sigma-a-b}$. Then $\ell p_i\in I_a$, so our assumption gives $\alpha \ell p_i\in J$ for every $i$. Therefore, $\alpha \ell\gamma=\sum_i(\alpha \ell p_i)q_i\in JI$, contradicting the choice of $\gamma$.

Hence, $\alpha I_1\subseteq J,$ or, in other words, $\alpha\in (J:I)_b.$ Since $b<\sigma-d+2$, Lemma \ref{lemm: colon-low-degree}, with $r=1$, gives $(J:I)_b=J_b$. Thus $\alpha\in J_b$, and so $\overline\alpha=0$ in $(R/J)_b$.
\end{proof}

\section{Nodal symmetrizer lemmas}
Let $V,W,U$ be vector spaces over a field $k$, and let $B:V\times W\to U$ be a bilinear map. Recall that the symmetrizer of $B$ is
$$\text{Symm}(B) = \{P\in \text{Hom}(V,W)\mid B(v_1,P(v_2))=B(v_2,P(v_1)) \text{ for all } v_1,v_2\in V\}.$$

We wish to iteratively apply the symmetrizer lemma to the bilinear maps $(R/J)_a \times (I/J)_b\to (I/J)_{a+b}.$ We begin with the discussion of the case $a<b$ which will always be the first symmetrizer to be applied. During the iteration process the degree inequality might be swapped so we will later in the section also establish a version for the case $a>b.$

\begin{theo}\label{thm: nodalsym}
If $0<a<b\leq \sigma -d+1$ and $a+b\leq \sigma-2$ then the symmetrizer of $(R/J)_a \times (I/J)_b\to (I/J)_{a+b}$ is $(I/J)_{b-a}.$
\end{theo}

\begin{proof}
More explicitly, we wish to show
$$\{P\in \text{Hom}((R/J)_a,(I/J)_b)\mid v_1P(v_2)=v_2P(v_1) \text{ for all } v_1,v_2\in (R/J)_a \} = (I/J)_{b-a},$$ where $m\in (I/J)_{b-a}$ corresponds to the multiplication map. First, we note that $(I/J)_{b-a}$ injects into the symmetrizer by Corollary \ref{cor: macaulay}.

We follow the approach of Donagi--Green and rewrite the symmetrizer condition as exactness in a Koszul complex.  Consider
$$(I/J)_{b-a} \longrightarrow (R/J)_a^*\otimes (I/J)_b \longrightarrow \bigwedge^2(R/J)_a^*\otimes (I/J)_{a+b},$$
where the first map is given by multiplication and the second is given by
$$P\longmapsto \bigl(v_1\wedge v_2\mapsto v_1P(v_2)-v_2P(v_1)\bigr).$$ 
By Corollary \ref{cor: macaulay}, $(I/J)_{b-a}$ injects into $(R/J)_a^*\otimes (I/J)_b$. Hence, the symmetrizer is $(I/J)_{b-a}$ if and only if the complex is exact in the middle. Dualizing the Koszul complex, exactness at the middle term is equivalent to exactness at the middle term of
$$\bigwedge^2 (R/J)_a\otimes (I/J)_{a+b}^* \longrightarrow
(R/J)_a\otimes (I/J)_b^* \longrightarrow (I/J)_{b-a}^*.$$ By Theorem \ref{thm: dualitynode}, the pairing $(I/J)_t\times (I/J)_{\sigma-t}\to (I^2/IJ)_\sigma\cong \CC$ is perfect for $t>0.$ Hence $ (I/J)_t^*\cong (I/J)_{\sigma-t}.$ Therefore we can identify the dualized version of the complex with 
$$ \bigwedge^2 (R/J)_a\otimes (I/J)_{\sigma-a-b} \xrightarrow{g'} (R/J)_a\otimes (I/J)_{\sigma-b} \xrightarrow{h'} (I/J)_{\sigma-b+a}.$$
Under this identification, and since the duality is given by multiplication one checks the map $g'$ is given by $g'(x\wedge y\otimes z)$=$x\otimes yz-y\otimes xz$ whereas $h'$ is just the multiplication map.

Consider the following commutative diagram
\[
\begin{tikzcd}[column sep=large, row sep=large]
\bigwedge^2 R_a \otimes I_{\sigma-a-b}
  \arrow[r,"g"]
  \arrow[d,"q_1"']
&
R_a \otimes I_{\sigma-b}
  \arrow[r,"h"]
  \arrow[d,"q_2"']
&
I_{\sigma-b+a}
  \arrow[d,"q_3"]
\\
\bigwedge^2 (R/J)_a \otimes (I/J)_{\sigma-a-b}
  \arrow[r,"g'"]
&
(R/J)_a \otimes (I/J)_{\sigma-b}
  \arrow[r,"h'"]
&
(I/J)_{\sigma-b+a}.
\end{tikzcd}
\]
The maps $g$ and $h$ are defined in a similar manner to $g'$ and $h'$.

Then note that $\ker(q_3)=J_{\sigma-b+a}$ and $h(\ker (q_2))=h(J_a\otimes I_{\sigma-b}+R_a\otimes J_{\sigma-b})=J_a I_{\sigma-b}+R_a J_{\sigma-b}.$ Now since $\sigma-b\geq d-1$, we have $\ker(q_3)=h(\ker (q_2)).$ Assume for the moment that the top sequence is exact in the middle. Then note by a simple diagram chase $\ker(q_3)=h(\ker (q_2))$ implies the bottom row is exact in the middle as well. 
Hence, we are left to prove the top row is exact in the middle. Let $s:=\sigma-a-b$ and we want to show that 
$$\bigwedge^2 R_a\otimes I_{s}\xrightarrow{g} R_a\otimes I_{s+a}
\xrightarrow{h}I_{s+2a}$$is exact in the middle.

A result of Green \cite{Green:Koszul} on the Koszul cohomology of projective space tells us that 
$$\bigwedge^2 R_a\otimes R_{s} \xrightarrow{g_R} R_a\otimes R_{s+a}
\xrightarrow{h_R} R_{s+2a}$$ is exact in the middle. Let $T\in R_a\otimes I_{s+a}$ and suppose $h(T)=0$.
Then by Green's result there exists an element $$S\in \bigwedge^2 R_a\otimes R_s$$ such that $g_R(S)=T$. We now modify $S$ without changing $g_R(S)$, so that $S$ lies in $\bigwedge^2 R_a\otimes I_s$. 

Note that we will use that our assumptions imply $s\geq 2.$ In fact if $s=1$ our sequence need not be exact. For example, when $s=1$, $R=k[x_0,x_1]$, $I=(x_1)$, and $a=2$, the element
$$T=x_0x_1\otimes x_0x_1^2-x_1^2\otimes x_0^2x_1\in R_2\otimes I_3$$
satisfies $h(T)=0$ but does not lie in the image of
$$g:\bigwedge^2R_2\otimes I_1\longrightarrow R_2\otimes I_3.$$
In this case $T=g(x_0x_1\wedge x_1^2\otimes x_0)$ and note that $x_0x_1\wedge x_1^2\otimes x_0$ is not in $\bigwedge^2 R_2\otimes I_1.$

The only ``problematic'' terms are of the form
$\omega\otimes x_0^s$ where  $\omega\in \bigwedge^2R_a.$ We claim that this can be modified so that $\omega$ lies in $\bigwedge^2I_a.$ Indeed, let $\omega=\sum p_i\wedge q_i$ and $p_i=c_ix_0^a+u_i$ and $q_i=d_ix_0^a+v_i$ where $u_i$ and $v_i$ are in $I_a.$ Expanding, we have $$\omega
=\sum_i(c_i x_0^a\wedge v_i+d_i u_i\wedge x_0^a+u_i\wedge v_i).$$ Then $g(S)=T\in R_a\otimes I_{s+a}$ implies $\omega=\sum_i u_i\wedge v_i.$ 

Hence, we may write $\omega\otimes x_0^s=\sum \ell_i u_i'\wedge m_i v_i'\otimes x_0^s,$ where $u_i=\ell_iu_i',$ $v_i=m_iv_i',$ and $\ell_i, m_i\in I_1$ (or, more generally $u_i$ and $v_i$ are sums of terms of this form). Now since  $s\geq 2$ for each term $\ell_iu_i'\wedge m_iv_i'\otimes x_0^s$, we may replace it by $$E_i=x_0u_i'\wedge m_iv_i'\otimes \ell_i x_0^{s-1}+ \ell_iu_i'\wedge x_0v_i'\otimes m_i x_0^{s-1}-x_0u_i'\wedge x_0v_i'\otimes \ell_i m_i x_0^{s-2}.$$
Then $E_i\in \bigwedge^2R_a\otimes I_s$, since the last tensor factors $\ell_i x_0^{s-1}$, $m_i x_0^{s-1}$, and
$\ell_i m_i x_0^{s-2}$ all lie in $I_s$. Moreover, one immediately checks that $g(E_i)=g(\ell_iu_i'\wedge m_iv_i'\otimes x_0^s)$.
\end{proof}

We now prove the other symmetrizer lemma when the inequality between the two degrees is reversed: 

\begin{theo}\label{thm: nodalsym-swapped}
Consider  $n,d \geq 3$ with $(n,d)\neq (3,3)$ and let $a,b$ be integers such that  $0<b\leq a\leq {d-1},$ $b<d-1,$ and $2b+a\leq \sigma.$ Then the symmetrizer of $(I/J)_b\times (R/J)_a \to (I/J)_{a+b}$ is $(R/J)_{a-b}.$
\end{theo}

\begin{proof}

First, we note that $(R/J)_{a-b}$ injects into the symmetrizer by Theorem \ref{thm:  macaulayside2}. As in the proof of Theorem \ref{thm: nodalsym}, we rewrite the
symmetrizer condition as exactness in the middle of the complex
$$(R/J)_{a-b} \longrightarrow (I/J)_b^*\otimes (R/J)_a \longrightarrow \bigwedge^2 (I/J)_b^*\otimes (I/J)_{a+b}. $$
The first map is induced by multiplication, while the second sends $P$ to $$ v_1\wedge v_2
\longmapsto v_1P(v_2)-v_2P(v_1).$$

We now dualize this complex. There are two dualities involved. First, Theorem \ref{thm: dualitynode} gives perfect pairings
$$(I/J)_r\times (I/J)_{\sigma-r} \longrightarrow (I^2/IJ)_\sigma\cong \CC.$$
Therefore, $(I/J)_r^*\cong (I/J)_{\sigma-r}.$ Second, let $K = (J:I)$ and we have low degree identifications between $K$ and $J$ by Lemma \ref{lemm: colon-low-degree}. Applying the residual-intersection duality of Eisenbud--Ulrich \cite[Theorem 2.2]{EU:Duality-socle} for the case $u = 0$, together with the low-degree identification of the residual quotient with $R/J$ by Lemma \ref{lemm: colon-low-degree} gives perfect pairings
$$(R/J)_r\times (I^2/IJ)_{\sigma-r} \longrightarrow (I^2/IJ)_\sigma\cong \CC$$
for $r<n(d-2).$ Hence $(R/J)_r^*\cong (I^2/IJ)_{\sigma-r}$ for $r<n(d-2).$ We apply this duality with $r=a$ and $r=a-b.$

Set $s:=\sigma-a-b.$
Using the two dualities above, the dualized complex becomes
$$ \bigwedge^2(I/J)_b\otimes (I/J)_s \xrightarrow{g'} (I/J)_b\otimes (I^2/IJ)_{s+b} \xrightarrow{h'} (I^2/IJ)_{s+2b}, $$
where
$$g'(A\wedge B\otimes C)=A\otimes BC-B\otimes AC$$
and $h'$ is the multiplication map. Consider the following commutative diagram:
$$
\begin{tikzcd}[column sep=large, row sep=large]
\bigwedge^2I_b\otimes I_s
  \arrow[r,"g"]
  \arrow[d, two heads, "q_1"']
&
I_b\otimes I^2_{s+b}
  \arrow[r,"h"]
  \arrow[d, two heads, "q_2"']
&
I^3_{s+2b}
  \arrow[d,"q_3"]
\\
\bigwedge^2(I/J)_b\otimes (I/J)_s
  \arrow[r,"g'"]
&
(I/J)_b\otimes (I^2/IJ)_{s+b}
  \arrow[r,"h'"]
&
(I^2/IJ)_{s+2b}.
\end{tikzcd}
$$

We now compare the kernels of the vertical maps. First,
$$h(\ker(q_2))=I_b\cdot (IJ)_{s+b} + J_{b} \cdot (I^{2})_{s+b}=(I^2J)_{s+2b}$$
since $s+b=\sigma-a\geq d$.
For the other kernel we have $\ker(q_3)=(IJ\cap I^3)_{s+2b}.$ 

We now show that these agree as $(IJ\cap I^3)_{\sigma-a+b}=(I^2J)_{\sigma-a+b}$. In fact, we show that the equality holds for any degree $r \geq 2d-2.$ This is sufficient since 
$$\sigma-a+b-(2d-2)\geq (n+1)(d-2)-(d-2)-(2d-2)=(n-2)(d-2)-2\geq 0.$$
One inclusion is obvious and for the other let $F\in (IJ\cap I^3)_{r}$ and write it as
$$
F=\sum_{i =0}^{n} A_i f_i\in (IJ\cap I^3)_r,$$ where $A_i\in I_{r-d+1}$, $f_0 = \de_{w} f$ and $f_i = \de_{x_{i}}f$. Now since $A_i\in I_{r-d+1}$, write 
$A_i= w^{r-d}\ell_i+\text{terms in }I^2,$ where $\ell_i\in I_1.$ Therefore, $F\equiv w^{r-d}G\pmod{I^2J},$ with $G:=\sum_{i}\ell_i f_i$ and so it remains to show that $w^{r-d}G\in I^2J.$ Note that since $F$ is in $I^3,$ we have that $G$ must also be in $I^3.$ Also, since $f$ has a node we have $f_0\in I^2$ and for $i=1,\ldots,n$ we have $f_{i}=w^{d-2}q_i+h_i$ with $h_i\in I^2,
$ where $q_1,\dots,q_n$ form a basis of $I_1.$ Hence
$$
G=\ell_0f_0+\sum_{i>0}\ell_i f_{i} \equiv w^{d-2}\sum_{i>0}\ell_iq_i\pmod{I^3},
$$
so $\sum_{i>0}\ell_iq_i=0$. Since the $q_i$'s form a basis write $\ell_0=\sum_j \beta_jq_j$ and $\ell_{i} = \sum_{j} \alpha_{ij} q_{j}$ for $i\geq 1$. Since $\sum_{i>0} \ell_{i} q_{i}= 0$ and $q_{i}$'s form a basis of $I_{1}$, we see that $\alpha_{ij} = - \alpha_{ji}$. Hence, $G$ is a linear combination of $\ell_{0} f_0$ and $q_if_{j}-q_jf_{i}$. We now show this implies $w^{d-2}G \in I^2J.$ For the first type of term, 
$$w^{d-2}\ell_0f_0=w^{d-2}\sum_{j} f_0 \beta_{j}q_j= \sum f_0 \beta_{j}(f_j-h_j)= \sum f_0 \beta_{j}f_j- \sum f_0 \beta_{j}h_j\in I^2J$$ since $f_0f_j\in I^2J$ and $h_jf_0\in I^2J.$
Also, $$w^{d-2}(q_if_j-q_jf_i)=(h_j f_i-h_i f_j) \in I^2J$$ since $f_i, f_{j}\in J$ and $h_i, h_{j}\in I^2.$

Now, $r\ge 2d-2$ gives $r-d\ge d-2$, hence $w^{r-d}G\in I^2J$. Since $F\equiv w^{r-d}G\pmod{I^2J}$, we conclude that $F\in I^2J$. 

Finally, we check that the top row is exact. Elements in the kernel of $h$ are generated by elements of type $A\otimes \frac{M}{A}-B\otimes \frac{M}{B},$ where $A,B\in I_b.$ Now the easy case is if $M=ABC$ so one can write $A\otimes BC-B\otimes AC$. If $C\in I_s$, we have $g(A\wedge B\otimes C)=A\otimes BC-B\otimes AC.$ Otherwise, $C=w^s$ and $A,B\in I^2.$ As in the previous exactness proof, we move one $I$-factor from each of $A$ and $B$ into $w^s$, producing factors of the form $\ell w^{s-1}$ and $m w^{s-1}$, which belong to $I_s$. These two moves create extra terms, so we add a third correction involving $\ell m w^{s-2}$ to cancel them. The resulting element lies in $\bigwedge^2 I_b\otimes I_s$ and maps under $g$ to $A\otimes Bw^s-B\otimes Aw^s$. 

Now for the case where $AB$ does not divide $M$ consider $G=\gcd(A,B)$ and also $A=A'G$ and $B=B'G.$ Now $M=A'B'GC$ and note that $C$ has degree at least $b$ since $s\geq b.$ We have two cases again:

\noindent \textbf{Case 1.}
Assume $C\in I.$ If either $A'$ or $B'$ is not in $I$ then $C\in I^2$ and pick a divisor $D$ of $C$ of degree $b$ such that $D$ and $\frac{C}{D}$ are both in $I$. Therefore, $D\in I_b$ and $A'\frac{C}{D}\in I_s$ and $B'\frac{C}{D}\in I_s.$ If both $A'$ and $B'$ are in $I$ it is clear no matter how we pick a divisor $D\in I_b$ we still have $A'\frac{C}{D}\in I_s$ and $B'\frac{C}{D}\in I_s.$ Hence, we can write $$A\otimes \frac{M}{A}-B\otimes \frac{M}{B}
=g\left(A\wedge D\otimes B'\frac{C}{D}\right)+
g\left(D\wedge B\otimes A'\frac{C}{D}\right).$$

\noindent \textbf{Case 2.} Assume $C\notin I$. Then $C=w^{s+r}$, where $r=\deg G$. Since
$B'C=M/A\in I^2$ and $A'C=M/B\in I^2$, we have $A',B'\in I^2$. Write $A'=\ell U$ and $B'=mV$, where $\ell,m\in I_1$ and $U,V\in I_{b-r-1}$. We remove one $I$-factor
from each of $A'$ and $B'$ and replace the missing degrees by powers of $w.$ Set $\widetilde A=w^{r+1}U$ and $\widetilde B=w^{r+1}V$. Note this breaks the original relation into three simpler relations, which correspond to the factorizations $$M=A\widetilde B(mw^{s-1})=\widetilde B\widetilde A(G\ell m w^{s-r-2})=\widetilde A B(\ell w^{s-1}).$$ 
The remaining factors are $mw^{s-1}$, $G\ell m w^{s-r-2}$, and $\ell w^{s-1}$. Since $r\leq b-2\leq s-2$, all three belong to $I_s$ and $$A\otimes\frac{M}{A}-B\otimes\frac{M}{B}=g(A\wedge\widetilde B\otimes mw^{s-1})+g(\widetilde B\wedge\widetilde A\otimes G\ell m w^{s-r-2})+g(\widetilde A\wedge B\otimes\ell w^{s-1}),$$ so the required element lies in the image of $g$.
\end{proof}

\begin{rema}
We don't claim that the numerical conditions $a\leq d-1$ and $b < d-1$ are optimal. However, these are enough for our purposes for recovering the Jacobian ideal in \S\ref{section:main-results}.
\end{rema}

\section{Reconstruction of the polynomial from its Jacobian ideal}

\begin{defi} A polynomial $f\in \CC[w,x_1,\ldots,x_n]_d$ is of \emph{Sebastiani--Thom type} if, after a linear change of coordinates, it can be written as $$f=f_1(w,x_1,\ldots,x_r)+f_2(x_{r+1},\ldots,x_n),$$
for some $0 \leq r < n$, where $f_1$ and $f_2$ are homogeneous polynomials of degree $d$, possibly zero.
\end{defi} 
If $d>3$ we make use of the following result of Zhenjian Wang: 
\begin{theo}[{\cite[Theorem 1.1]{Wang:determined-by-Jacobian}}]\label{thm: wang-jacobian}
Let $f,g\in \CC[w,x_1, \ldots,x_n]_d$ be homogeneous polynomials of degree $d\geq 3$. Suppose that $J_f=J_g$ and that $f\notin \CC^*g$. Then either $V(f)\subset \PP^n$ has a singular point of multiplicity $d-1$, or $f$
is of Sebastiani--Thom type.
\end{theo}

This immediately gives the following corollary: \begin{coro}\label{cor: recover-from-jacobian}
Let $f\in \CC[w, x_1,\ldots,x_n]_d$, with $d>3$, and suppose that $V(f)\subset \PP^n$ has a unique singular point, which is an ordinary double point. Then $f$ is determined up to a nonzero scalar by its Jacobian ideal $J_f$.
\end{coro}

\begin{proof}
Suppose that $J_g=J_f$ for some $g\in \CC[w,x_1,\ldots,x_n]_d$. If $g\notin\CC^*f$, then Theorem~\ref{thm: wang-jacobian} implies that either $V(f)$ has a singular point of multiplicity $d-1$, or $f$ is of Sebastiani--Thom type. The first alternative is impossible, since the unique singular point of $V(f)$ has multiplicity $2<d-1$.

Suppose that $f$ is of Sebastiani--Thom type. If $f_2=0$ then $f=f_1(w,x_1,\dots x_r).$ Since the singular locus is a point we must have $r=n-1.$ But note that in this case the multiplicity of the singular point is $d\geq 3,$ a contradiction.

Otherwise, there is a nontrivial decomposition $V=V_1\oplus V_2$ such that $f=f_1+f_2$. Write the singular point as $p=[a:b]$, where $a\in V_1$ and $b\in V_2$. If $a,b\neq0$, then every point $[sa:tb]$, with $[s:t]\in\PP^1$, is singular. This contradicts the fact that $p$ is isolated. Hence one of $a,b$ is zero so assume $b=0$. After choosing coordinates on $V_1$, we may take $p=[1:0:\cdots:0]$. In the affine chart $w=1$, the local equation is $f_1(1,x_1,\ldots,x_r)+f_2(y_1,\ldots,y_s).$ Since $d>2$, the second summand contributes no quadratic terms. Thus the quadratic part is independent of the $y$ variables and is degenerate, contradicting the assumption that $p$ is a node.
\end{proof}

We now handle the case of $d=3$:
\begin{prop}\label{prop:recover-cubic}
Assume that $d=3$ and the polynomial structure on $R=\CC[w,x_1,\ldots,x_n]$ and the ideal $I=(x_1,\ldots,x_n)$ of the node have been recovered. Then $J_2\subset I_2$ determines $f$ up to a nonzero scalar.
\end{prop}

\begin{proof}
Since the node is at $[1:0:\cdots:0]$, we  write $f=wQ+C$, where $Q\in \CC[x_1,\ldots,x_n]_2$ is non-degenerate and $C\in \CC[x_1,\ldots,x_n]_3$. Hence $$J_2=\left\langle Q,\, wQ_{x_1}+C_{x_1},\ldots,wQ_{x_n}+C_{x_n}\right\rangle. $$
Since $Q$ is non-degenerate, the linear forms $Q_{x_1},\ldots,Q_{x_n}$ are linearly independent. Therefore $J_2\cap(I^2)_2=\langle Q\rangle$, so we recover a nonzero element $q=\lambda Q$ for some $\lambda\in \CC^*$.

Let $\pi:I_2\to I_1$ be the map taking $wL+B$ to $L$, where $L\in I_1$ and $B\in(I^2)_2$. For each $i$, choose $G_i\in J_2$ such that $\pi(G_i)=q_{x_i}$ and write $G_i=wq_{x_i}+A_i$. Since
$\ker(\pi|_{J_2})=\langle q\rangle$, there is a scalar $t_i$ such that $A_i=\lambda C_{x_i}+t_iq$.

The scalars $t_i$ are determined by $$\frac{\partial A_i}{\partial x_j} -\frac{\partial A_j}{\partial x_i} =t_iq_{x_j}-t_jq_{x_i}.$$
A solution exists by the preceding expression for $A_i$, and it is unique because $q_{x_1},\ldots,q_{x_n}$ are linearly independent. Thus we recover $B_i:=A_i-t_iq=\lambda C_{x_i}$. Euler's identity gives $\lambda C=\frac{1}{3}\sum_i x_iB_i$, and hence
$wq+\frac{1}{3}\sum_i x_iB_i=\lambda f$. So $f$ is recovered up to a nonzero scalar.
\end{proof}

\section{Reconstruction of the Jacobian ideal from periods} \label{section:main-results}
\subsection{Infinitesimal Torelli}
We begin by proving infinitesimal Torelli, i.e., we show that the differential of the period map is injective. Previous work of Wang \cite{Wang:deformation-nodal} showed this for nodal hypersurfaces under the hypothesis $d\geq n+1,$  where $n\geq 3.$ For hypersurfaces with one node we remove this assumption and show:
\begin{prop}\label{prop:infinitesimal-Torelli}
Let $n,d\geq 3$, and let $X=V(f)\subset \PP^n$ be a nodal hypersurface of degree $d$ in $\PP^n.$ If $(n,d)\notin \{(3,3),(4,3),(4,4),(6,3)\}$ the multiplication map $$ (I/J)_{d} \to \bigoplus_{p+q = n-1}\Hom (\IH_{\prim}^{p,q}(X), \IH_{\prim}^{p-1, q+1}(X))$$ is injective. If $X$ has exactly one node, the same conclusion holds for every $(n,d)\neq(3,3).$
\end{prop}

\begin{rema}
At a general point $[X] \in \cM_{n,d}^{\text{1-node}}$, we have the identification $$(I/J)_d \simeq T_{[X]}(\cM_{n,d}^{\text{1-node}}).$$
At an arbitrary point, $(I/J)_d$ can be identified with the tangent space of a local transverse slice to the $\GL(n+1)$-orbit of $f$ in the one-nodal locus in $R_d$. More generally, let $X$ be a hypersurface with any number of nodes and let $I$ be the ideal of the nodes. If $\cU$ is a smooth base of an effective equisingular deformation of $X$, then its tangent space naturally injects into $(I/J)_d$ (see for instance \cite{Wang:deformation-nodal}). For such a family, the relevant components of the period differential are given by multiplication (up to nonzero scalars), as in the proof of Proposition \ref{prop:infinitesimal-period-map-multiplication}. Hence, under the hypotheses of Proposition \ref{prop:infinitesimal-Torelli}, the differential of the period map is injective for any such deformation.

\end{rema}

\begin{proof}
Let$$ t=\left(\left\lfloor\frac{n}{d}\right\rfloor+1\right)d-n-1.$$
It is enough to prove injectivity of one component of the multiplication map. Let $q=\lfloor n/d\rfloor$ and note that outside the four pairs $(n,d)\in\{(3,3),(4,3),(4,4),(6,3)\}$, we have $q<\lfloor (n-1)/2\rfloor$.

The proof of Proposition~\ref{prop:intersection-cohomology} works in the same way for any number of nodes for the two Hodge pieces corresponding to $q$ and $q+1$, since only $R$ and the ideal $I$ of the nodes occur in these degrees (see \cite[(2.2.1)]{DSW:A-generalizationII}). When $n$ is even, the middle piece is given by the kernel of evaluation at all the nodes. Thus $(R/J)_t$ is the first nonzero Hodge-graded piece of
$\IH_{\prim}^{n-1}(X).$ Under these identifications, the component we consider is induced by multiplication: $$(I/J)_d\times(R/J)_t\longrightarrow(I/J)_{d+t}.$$ If the target Hodge piece is represented by $(R/J)_{d+t}$ instead, the same product is viewed in the natural inclusion
$$(I/J)_{d+t}\hookrightarrow(R/J)_{d+t}.$$

If $t=0$, multiplication by $1$ is the identity on $(I/J)_d$. If $t>0$, then $n\geq 2q+3$ outside the four excluded pairs, and so
$(n+2)(d-2)-2(d+t)>0.$ Thus we may apply Proposition \ref{rema: nondegknodes} with $a=d$ and $b=t$ which implies that the multiplication map is non-degenerate in the $(I/J)_d$ factor.

It remains to treat the one-nodal cases for $(n,d)\in \{(4,3),(4,4),(6,3)\}$. The case $(4,3)$ amounts to showing $(I/J)_3 \times (I/J)_1\to (I/J)_4$ is non-degenerate in the first term. But this follows from Theorem \ref{thm:  macaulayside2} which gives the stronger statement that $(R/J)_3 \times (I/J)_1\to (I/J)_4$ is nondegenerate in the first term. The other two pairs can be treated similarly.
\end{proof}

\begin{rema}
Note that in the case $(n,d)=(3,3)$ the infinitesimal period map has target zero so it cannot be injective since the equisingular tangent space $(I/J)_3$ is nonzero.
\end{rema}

\subsection{A first reconstruction argument}
We first treat separately the easier case $d\mid n+2$. In this situation, the downward reconstruction uses only the first symmetrizer lemma, while the second symmetrizer lemma is needed only at the final step to recover the position of the node. Once this is known, the polynomial structure is recovered directly.

Let $X=V(f)\subset \PP^n$ with $f\in R=\CC[w,x_1,\dots, x_{n}]$ be a hypersurface of degree $d\geq 3$ with one node. In this section we show: 
\begin{theo}\label{thm: t=1}
If $n, d \geq 3$ are positive integers with $d \mid n+2$ and $(n,d) \neq (4,3)$, then the map $\mathcal{P}_{n,d}^{\textnormal{1-node}}$ is generically injective.
\end{theo}

\begin{proof}
Since $d\cP_{n,d}^{\textnormal{1-node}}$ is injective by Proposition \ref{prop:infinitesimal-Torelli}, as in Donagi~\cite{donagi:generic-torelli} to show the period map is generically injective, it suffices to recover $f$ up to projective equivalence from the infinitesimal variation of the Hodge structure.

Recall by Proposition \ref{prop:infinitesimal-period-map-multiplication} that the first piece of the infinitesimal variation of the Hodge structure on the intersection cohomology of $X$ is given by the multiplication 
$(R/J)_t \times (I/J)_d\to (R/J)_{t+d},$ where $t=\left(\left\lfloor\frac{n}{d}\right\rfloor+1\right)d-n-1$ (when the target Hodge piece is $(I/J)_{t+d}$ the same product is viewed in the natural inclusion
$$(I/J)_{d+t}\hookrightarrow(R/J)_{d+t}$$ and this does not influence the symmetrizer calculation). Note the assumption $d|(n+2)$ implies that $t=1.$ Hence, the infinitesimal variation gives the multiplication map $(R/J)_1\times (I/J)_d\to (R/J)_{d+1}.$ 

\begin{rema}
The case $(n,d)=(4,3)$, corresponding to a cubic threefold, is excluded, since in this case the first nontrivial graded piece is $(I/J)_1$, and our argument does not apply.
\end{rema}

We will now show that one can recover $f$ (up to projective equivalence) from the infinitesimal variation. In other words, we suppose we are given vector spaces $A_1,B_d$, and $B_{d+1}$ together with a bilinear map $A_1 \times  B_d \to B_{d+1}$. We know that there should exist some $f$ with Jacobian ideal $J$ such that the following diagram is commutative and the vertical maps $\alpha_{1}, \beta_d$, and $\beta_{d+1}$ are isomorphisms:

\[
\begin{tikzcd}[column sep=1.2em]
(R/J)_1
    \arrow[d,"\alpha_{1}"']
    \arrow[r,phantom,"\times"]
&
(I/J)_d
    \arrow[d,"\beta_d"']
    \arrow[r,"\mu_d"]
&
(I/J)_{d+1}
    \arrow[d,"\beta_{d+1}"]
\\
A_1
    \arrow[r,phantom,"\times"]
&
B_d
    \arrow[r,""']
&
B_{d+1}.
\end{tikzcd}
\]

Following the ideas of Donagi, we want to iterate the symmetrizer construction. Define $ B_{d-1}:=\text{Symm}(A_1\times B_d\to B_{d+1}),$ which comes with the map 
$$ A_1\times B_{d-1}\to B_d $$
given by evaluation. By the nodal symmetrizer lemma \ref{thm: nodalsym}, the symmetrizer of the top row is $(I/J)_{d-1}$ and we claim one then obtains a commutative diagram

$$
\begin{tikzcd}[column sep=1.2em]
(R/J)_1
    \arrow[d,"\alpha_{1}"']
    \arrow[r,phantom,"\times"]
&
(I/J)_{d-1}
    \arrow[d,"\beta_{d-1}"']
    \arrow[r,"\mathrm{}"]
&
(I/J)_d
    \arrow[d,"\beta_d"]
\\
A_1
    \arrow[r,phantom,"\times"]
&
B_{d-1}
    \arrow[r,"\text{}"']
&
B_d.
\end{tikzcd}
$$
To see this, let $\alpha_{1}:(R/J)_1\xrightarrow{\sim}A_1$, $\beta_d:(I/J)_d\xrightarrow{\sim}B_d$, and $\beta_{d+1}:(I/J)_{d+1}\xrightarrow{\sim}B_{d+1}$ be the compatible isomorphisms. For $p\in(I/J)_{d-1}$, define $\beta_{d-1}(p)(a):=\beta_d\bigl(\alpha^{-1}(a)p\bigr)$. The compatibility of the multiplication maps and the commutativity of multiplication show that $\beta_{d-1}(p)$ belongs to $B_{d-1}$. Conversely, if $\Phi\in B_{d-1}$, then $\widetilde{\Phi}:=\beta_d^{-1}\circ\Phi\circ\alpha_{1}:(R/J)_1\longrightarrow(I/J)_d$ belongs to the symmetrizer of $(R/J)_1\times(I/J)_d\to(I/J)_{d+1}$. By the nodal symmetrizer lemma, there is a unique $p\in(I/J)_{d-1}$ such that $\widetilde{\Phi}(x)=xp$. Hence $\beta_{d-1}:(I/J)_{d-1}\xrightarrow{\sim}B_{d-1}$ is an isomorphism.

Finally, $\mathrm{ev}\bigl(\alpha_{1}(x),\beta_{d-1}(p)\bigr) =\beta_{d-1}(p)(\alpha_{1}(x)) =\beta_d(xp),$ which proves that the diagram
commutes.

Repeating the construction recovers spaces $B_m\simeq (I/J)_m,$ where $1\leq m\leq d+1,$ together with all multiplication maps $A_1\times B_m\longrightarrow B_{m+1}.$ When $m=1$, we are left with: 
$$ B_{1} \times A_{1} \to B_{2}.$$
\iffalse
$$
\begin{tikzcd}[column sep=1.2em]
(I/J)_1
    \arrow[d,"\beta_1"']
    \arrow[r,phantom,"\times"]
&
(R/J)_1
    \arrow[d,"\alpha_{1}"']
    \arrow[r,"\mathrm{}"]
&
(I/J)_2
    \arrow[d,"\beta_2"]
\\
B_1
    \arrow[r,phantom,"\times"]
&
A_1
    \arrow[r,"\mathrm{}"']
&
B_2
\end{tikzcd}
$$
\fi
We now want to recover an inclusion of $B_1$ into $A_1$ and have the position of the node. For this, we take one final symmetrizer, namely the symmetrizer of the recovered map $B_1\times A_1\to B_2$. Under the identifications obtained above, this corresponds to the symmetrizer of $I_1\times R_1\to (I/J)_2$. If $d>3$, then $J_2=0$, so this is simply the multiplication map $I_1\times R_1\to I_2$. Its symmetrizer is one-dimensional and is generated by the inclusion $I_1\hookrightarrow R_1$.  If $d=3$ then we need to understand the symmetrizer of $I_1\times R_1\to (I/J)_2$. By Theorem \ref{thm: nodalsym-swapped} again this is given by inclusion.

It follows that the final symmetrizer of $B_1\times A_1\to B_2$ is also one-dimensional. Choose a nonzero map $\varphi:B_1\to A_1$ in this symmetrizer and an isomorphism $\beta_1:I_1\xrightarrow{\sim}B_1$. Since $\varphi\circ\beta_1:I_1\to A_1$ is injective, we may extend it to an isomorphism $\alpha:R_1\xrightarrow{\sim}A_1$.

The multiplication map $A_1\times B_1\to B_2$ then induces a polynomial-structure map $I_2=R_1I_1\to B_2$. Iterating the construction, the maps $A_1\times B_m\to B_{m+1}$ determine polynomial-structure maps $I_{m+1}\to B_{m+1}$. We continue until degree $d-1$. The resulting map $I_{d-1}\to B_{d-1}\simeq (I/J)_{d-1}$ corresponds to the natural quotient map, and therefore has kernel $J_{d-1}$. Since the Jacobian ideal is generated by its degree $(d-1)$ part, this recovers $J$ up to projective equivalence. Finally, the theorem then follows from Corollary \ref{cor: recover-from-jacobian} and Proposition \ref{prop:recover-cubic}.
\end{proof}

\subsection{Proof of theorem}

We now show the general result.
\begin{theo} \label{theo:main-thm-modulo-cox-green}
If $n,d \geq 3$ are positive integers which do not belong to the following possible exceptions:
\begin{enumerate}
\item $(n,d)\in \{(3,3), (4,3), (4,4),(6,3)\}$, or 
\item $d\mid n+1$, or
\item $d$ is even and $\gcd(d,n+1)=\frac{d}{2}$,
\end{enumerate} 
the period map $\mathcal{P}_{n,d}^{\textnormal{1-node}}$ is generically injective.
\end{theo}

We note that the third exceptional case will be treated separately in Proposition \ref{prop:Cox-Green-method} due to the reason explained in the remark below.

\begin{rema}\label{rema: exceptional}
We explain the exceptional cases. The cases in (1) are excluded since the first nontrivial graded piece is a degree piece of $I/J$ rather than a positive degree piece of $R/J$. 

The second exception $d\mid(n+1)$ implies $t=0$, in which case the first factor is $(R/J)_0\simeq \CC$. This is the same, and the most crucial, obstruction that appears in Donagi's argument.

Finally, if $d$ is even and $\gcd(d,n+1)=d/2$, we will see that the common divisor appearing in the reconstruction is as large as possible. In this case the relevant multiplication already reaches degree $d$, where the Jacobian relations appear, so it can no longer be identified with ordinary polynomial multiplication. We follow the methods of \cite{Cox-Green} to remedy this issue in Proposition \ref{prop:Cox-Green-method}.
\end{rema}

\begin{rema}
Note the theorem is false in the case $(n,d)=(3,3)$ of cubic surfaces (as in the smooth case). Indeed, the primitive intersection cohomology of a one-nodal cubic surface is entirely of type $(1,1)$, so the period map is constant, while its source has dimension $3$.    
\end{rema}
\begin{proof}
Since $d\cP_{n,d}^{\textnormal{1-node}}$ is injective by Proposition \ref{prop:infinitesimal-Torelli}, as in Donagi~\cite{donagi:generic-torelli} to show the period map is generically injective, it suffices to recover $f$ up to projective equivalence from the infinitesimal variation of the Hodge structure. By Proposition \ref{prop:infinitesimal-period-map-multiplication}, the first piece of the infinitesimal variation of the Hodge structure on the intersection cohomology of $X$ is given by the multiplication
$(R/J)_t \times (I/J)_d\to (R/J)_{t+d},$ where $t=\left(\left\lfloor\frac{n}{d}\right\rfloor+1\right)d-n-1$ (when the target Hodge piece is $(R/J)_{t+d}$ the same product is viewed in the natural inclusion
$$(I/J)_{t+d}\hookrightarrow(R/J)_{t+d}$$ and this does not influence the symmetrizer calculation).

We will now show that one can recover $f$ (up to projective equivalence) from the infinitesimal variation. In other words, we suppose we are given vector spaces $A_t,B_d,$ and $ B_{t+d}$ together with a bilinear map $A_t \times  B_d \to B_{t+d}$. We know that there should exist some $f$ with Jacobian ideal $J$ such that the following diagram is commutative and the vertical maps $\alpha_t, \beta_d$ and $\beta_{t+d}$ are isomorphisms:

\[
\begin{tikzcd}[column sep=1.2em]
(R/J)_t
    \arrow[d,"\alpha_t"']
    \arrow[r,phantom,"\times"]
&
(I/J)_d
    \arrow[d,"\beta_d"']
    \arrow[r,""]
&
(I/J)_{t+d}
    \arrow[d,"\beta_{t+d}"]
\\
A_t
    \arrow[r,phantom,"\times"]
&
B_d
    \arrow[r,""']
&
B_{t+d}.
\end{tikzcd}
\]    

Following the ideas of Donagi, we want to iterate the symmetrizer construction. Define $ B_{d-t}:=\text{Symm}(A_t\times B_d\to B_{t+d}).$ This comes with the map $$ A_t\times B_{d-t}\to B_d $$ given by evaluation. By the first nodal symmetrizer lemma (Theorem \ref{thm: nodalsym}), the symmetrizer of the top row is $(I/J)_{d-t}$ and we claim one then obtains a commutative diagram
$$
\begin{tikzcd}[column sep=1.2em]
(R/J)_t
    \arrow[d,"\alpha_t"']
    \arrow[r,phantom,"\times"]
&
(I/J)_{d-t}
    \arrow[d,"\beta_{d-t}"']
    \arrow[r,"\mathrm{}"]
&
(I/J)_d
    \arrow[d,"\beta_d"]
\\
A_t
    \arrow[r,phantom,"\times"]
&
B_{d-t}
    \arrow[r,"\text{}"']
&
B_d.
\end{tikzcd}
$$
To see this, let $\alpha_t:(R/J)_t\xrightarrow{\sim}A_t$, $\beta_d:(I/J)_d\xrightarrow{\sim}B_d$, and $\beta_{d+t}:(I/J)_{t+d}\xrightarrow{\sim}B_{t+d}$ be the compatible isomorphisms. For $p\in(I/J)_{d-t}$, we should have $\beta_{d-t}(p)(a):=\beta_d\bigl(\alpha_t^{-1}(a)p\bigr)$ and note this defines $\beta_{d-t}$ uniquely. The compatibility of the multiplication maps and the commutativity of multiplication show that $\beta_{d-t}(p)$ belongs to $B_{d-t}$. Conversely, if $\Phi\in B_{d-t}$, then $\widetilde{\Phi}:=\beta_d^{-1}\circ\Phi\circ\alpha_t:(R/J)_t\longrightarrow(I/J)_d$ belongs to the symmetrizer of $(R/J)_t\times(I/J)_d\to(I/J)_{d+t}$. By the nodal symmetrizer lemma, there is a unique $p\in(I/J)_{d-t}$ such that $\widetilde{\Phi}(x)=xp$. Hence $\beta_{d-t}:(I/J)_{d-t}\xrightarrow{\sim}B_{d-t}$ is an isomorphism. Finally, $\text{ev}\bigl(\alpha_t(x),\beta_{d-t}(p)\bigr)
=\beta_{d-t}(p)(\alpha_t(x))
=\beta_d(xp),$ which proves that the diagram
commutes.

Now there are two possibilities. First, if $t<d-t$ then one applies another step of the first symmetrizer lemma (Theorem \ref{thm: nodalsym}). Otherwise, we can apply the second symmetrizer lemma (Theorem \ref{thm: nodalsym-swapped}) since $d-t<d-1.$ Similarly, one obtains a commutative diagram
$$
\begin{tikzcd}[column sep=1.2em]
(I/J)_{d-t}
    \arrow[d,"\beta_{d-t}"']
    \arrow[r,phantom,"\times"]
&
(R/J)_{2t-d}
    \arrow[d,"\alpha_{2t-d}"']
    \arrow[r,"\mathrm{}"]
&
(R/J)_t
    \arrow[d,"\alpha_t"]
\\
B_{d-t}
    \arrow[r,phantom,"\times"]
&
A_{2t-d}
    \arrow[r,"\text{}"']
&
A_t.
\end{tikzcd}
$$
One then iterates the process, swapping the two lemmas as necessary until we are left with degree $k$ pieces, where $k=\gcd(d,t)=\gcd(d,n+1).$ There are two possible cases: 

\noindent \textbf{Case 1.}
$$
\begin{tikzcd}[column sep=1.2em]
(I/J)_k
    \arrow[d,"\beta_k"']
    \arrow[r,phantom,"\times"]
&
(R/J)_k
    \arrow[d,"\alpha_{k}"']
    \arrow[r,"\mathrm{}"]
&
(I/J)_{2k}
    \arrow[d,"\beta_{2k}"]
\\
B_k
    \arrow[r,phantom,"\times"]
&
A_k
    \arrow[r,"\mathrm{}"']
&
B_{2k}.
\end{tikzcd}
$$
We now want to recover an inclusion of $B_k$ into $A_k$ and have the position of the node. For this, we take one final symmetrizer, namely the symmetrizer of the recovered map $B_k\times A_k\to B_{2k}$. Under the identifications obtained above, this corresponds to the symmetrizer of $I_k\times R_k\to (I/J)_{2k}$. By Theorem \ref{thm: nodalsym-swapped} its symmetrizer is one-dimensional and is generated by the inclusion $I_k\hookrightarrow R_k$.  Hence, the final symmetrizer of $B_k\times A_k\to B_{2k}$ is also one-dimensional and so we recover its image inside $A_k$ using the inclusion $\iota:B_k\hookrightarrow A_k$ obtained from the final symmetrizer.

We now explain how to recover the polynomial structure on $A_k.$ If $k=1$  choose a nonzero map $\varphi:B_1\to A_1$ in this symmetrizer and an isomorphism $\beta_1:I_1\xrightarrow{\sim}B_1$. Since $\varphi\circ\beta_1:I_1\to A_1$ is injective, we may extend it to an isomorphism $\alpha:R_1\xrightarrow{\sim}A_1$.

If $k\geq 2$ note that our assumptions imply $2k<d-1$ and so $J_k=J_{2k}=0.$ Let $m: A_k\otimes B_k \to B_{2k}$ and consider the natural map $s:A_k\otimes B_k\to \Sym^2 A_k$ which sends $a \otimes b$ to the representative of $a \otimes \iota(b)$ in $\Sym^2 A_k.$ Let $L:=s(\ker m)\subset\Sym^2A_k.$ Under the identifications obtained above, $L$ corresponds exactly to the full polynomial-multiplication kernel, i.e., $L=\ker(\Sym^2R_k\longrightarrow R_{2k}).$ Indeed, since $R_k=\mathbf Cw^k\oplus I_k,$ the only symmetric product having no factor in $I_k$ is $w^k\otimes w^k.$ This term cannot occur in a multiplication relation as evaluating at the node shows that its product $w^{2k}$ cannot be canceled by terms containing a factor from $I_k.$ So, every multiplication relation has a factor in $I_k$ and therefore arises from $\ker m.$

Now by \cite[Lemma 4.2]{donagi:generic-torelli} the known subspace $L\subset\Sym^2A_k$ recovers polynomial structure on $A_k$ up to a linear change of coordinates. Since Donagi recovers the polynomial structure only up to a linear change of variables, we may choose coordinates so that $\iota(B_k)$ corresponds to $I_k\subset R_k,$ making the inclusion diagram commute.

The multiplication map $A_k\times B_k\to B_{2k}$ then induces a polynomial-structure map $I_{2k}=R_kI_k\to B_{2k}$. Before continuing the upward iteration, we record the non-degeneracy statement that will be used when the codomain is an $R/J$-piece.

\medskip
\noindent\emph{Claim.} Let $m<d-1$ and $2\leq b<d-1$. Then multiplication is non-degenerate in the first factor on
$$(R/J)_m\times (I^2)_b\longrightarrow (I/J)_{m+b}.$$

We begin by proving the claim when $b=2$.
Since $m<d-1$, we have $(R/J)_m=R_m$. Suppose that there exists $\gamma\in R_m$ that satisfies $\gamma(I^2)_2=0$ in $(I/J)_{m+2}.$ Set $K=(J:I)$ and note for every $\ell\in I_1$ we have $(\gamma\ell)I_1\subseteq J$, and therefore $\gamma\ell\in K_{m+1}$.

If $m<d-2$, then $K_{m+1}=0$ by Lemma \ref{lemm: colon-low-degree}. Hence $\gamma\ell=0$ for every $\ell\in I_1$, and therefore $\gamma=0$. Suppose now that $m=d-2$. Again by the lemma we have $K_{d-1}=J_{d-1}$. It follows that $\gamma\ell\in J$ for every $\ell\in I_1$, so $\gamma\in K_{d-2}=0$, again by Lemma \ref{lemm: colon-low-degree}. This proves the claim for $b=2$.

Now let $b>2$ and suppose that $\gamma(I^2)_b=0$ in $(I/J)_{m+b}$. Fix $q\in (I^2)_2$. Since $(I^2)_b=(I^2)_2R_{b-2}$, the class of $\gamma q$ in $(I/J)_{m+2}$ is annihilated by every element of $(R/J)_{b-2}$. Since $m+b<\sigma$, Corollary \ref{cor: macaulay} implies that $\gamma q=0$ in $(I/J)_{m+2}$. This holds for every $q\in (I^2)_2$, and the case $b=2$ therefore gives $\gamma=0$. This proves the claim.

We next reverse the sequence of symmetrizer constructions and iterate upward. Suppose that the polynomial structures on the two factors of one of the recovered multiplication maps have already been constructed.

If the codomain is identified with an $I/J$-piece, no additional choice is required. 

Suppose instead that the codomain is an $R/J$-piece. Thus we have a recovered map $\mu: A_a\times B_b\to A_m$, where $m=a+b$. Its image corresponds to $(I/J)_m\subset (R/J)_m$, so $\mu$ determines a map $\beta_m:I_m \to B_m$ and an inclusion $\iota_m:B_m\hookrightarrow A_m$. Since $R_m=I_m\oplus \CC w^m$, it remains only to recover the element of $A_m$ corresponding to $w^m$. If $k = 1$, the first upward step recovers $B_2$. Consequently, whenever an $R/J$-piece occurs later in the upward iteration, the degree $b$ of the accompanying $I/J$-piece satisfies $b\geq 2$. Moreover, until we reach degree $d-1$, we have $b<d-1$.

The next map in the upward iteration has the form
$\nu: A_m\times B_b\to C_{m+b}$, where $C_{m+b}$ is either an $R/J$-piece or an $I/J$-piece. In either case, the image of this multiplication map lies in the subspace corresponding to $(I/J)_{m+b}$.

Let $u_m\in A_m$ denote the unknown element corresponding to $w^m.$ Then we use the associativity relation
$$w^mxy=(w^{m-r}x)(w^ry)$$ to define $u_m.$ For $1\leq r\leq b-1$ and for $x\in I_r$ and $y\in I_{b-r}$ we require 
$$\nu(u_m,\beta_{b}(xy))=\nu(\beta_{m}(w^{m-r}x),\beta_{b}(w^r y)).$$
These identities determine $u_m$ uniquely. Indeed, if $u_m'$ is another element satisfying them, then
$\nu(u_m-u_m',\beta_b(xy))=0$ for every $r$, $x$, and $y$ as above. Such products $xy$ span $(I^2)_b$, so $u_m-u_m'$ annihilates $(I^2)_b$. The claim implies that $u_m=u_m'.$

We continue upward in this way. If the codomain is an $I/J$-piece, its polynomial structure is recovered directly from multiplication. If the codomain is an $R/J$-piece, we first recover its $I/J$-subspace and then recover the remaining class of $w^m$ from the next multiplication map by the preceding argument.

\noindent \textbf{Case 2.} The other possibility is that we arrive at the commutative diagram:
$$
\begin{tikzcd}[column sep=1.2em]
(I/J)_k
    \arrow[d,"\beta_k"']
    \arrow[r,phantom,"\times"]
&
(R/J)_k
    \arrow[d,"\alpha_{k}"']
    \arrow[r,"\mathrm{}"]
&
(R/J)_{2k}
    \arrow[d,"\alpha_{2k}"]
\\
B_k
    \arrow[r,phantom,"\times"]
&
A_k
    \arrow[r,"\mathrm{}"']
&
A_{2k}
\end{tikzcd}
$$
Then the inclusion of $B_k$ into $A_k$ is recovered as in the previous case and one obtains again a polynomial structure on $B_k$ and $A_k.$ 

The difference from the previous case is how we will get a polynomial structure on $A_{2}$ in the case $k=1.$ The multiplication map $A_1\times B_1\to A_2$ induces a polynomial-structure map $I_2=R_1I_1\to B_2,$ where $B_2$ is defined as the image of the map. Hence, as before, we need to identify the element corresponding to $w^2.$ As the piece $(I/J)_1$ is only in degree one we can no longer use an associativity relation as in Case 1.

Instead, we look higher up at the previous pairings and let $\ell$ be the largest integer for which we have a bilinear map $A_{\ell-1}\times B_{1}\longrightarrow A_{\ell},$
which corresponds to $$(R/J)_{\ell-1}\times (I/J)_1\longrightarrow (R/J)_{\ell}.$$ Then the previous two maps must be $$A_{\ell}\times B_{1}\longrightarrow B_{\ell+1},$$ and $$B_{\ell+1}\times A_{\ell}\longrightarrow C_{2\ell+1},$$ where $C_{2\ell+1}$ corresponds to either $(R/J)_{2\ell+1}$ or $(I/J)_{2\ell+1}.$ 

Suppose for the moment that $t\neq d-1.$

Now note that this implies that we cannot have $t=\ell$ and $d=\ell+1$ and so we must have $2\ell+1\leq d$ since 
$$B_{\ell+1}\times A_{\ell}\longrightarrow C_{2\ell+1},$$ cannot be the top bilinear map. Therefore, $J_m=0$ for $m\leq \ell+1.$ Now recall we have a partial polynomial structure on $A_2$ on the part corresponding to $I_2.$ In other words, we have a polynomial map $I_2\to A_2.$ Iterating upwards, we find polynomial maps $(I^{j-1})_j\to A_j$ for $2\leq j\leq \ell$ and a map $(I^{\ell})_{\ell+1}\to B_{\ell+1}.$ We now improve these by using $\nu : B_{\ell+1}\times A_{\ell}\longrightarrow C_{2\ell+1}.$

First, recover $A_2$ by defining $u_2$ (the element corresponding to $w^2$) as follows: $$\nu(u_2y_1\dots y_{\ell-1},y_\ell\dots y_{2\ell-1})=\nu(wy_1\dots y_{\ell}, wy_{\ell+1}\dots y_{2\ell-1}) $$ in $C_{2\ell+1},$ where $y_i \in I_1.$ Note that the right side is known since $wy_1\dots y_{\ell}\in (I^\ell)_{\ell+1}\subset B_{\ell+1}$ and $wy_{\ell+1}\dots y_{2\ell-1}$ belongs to the recovered part of $A_\ell.$ As before, $u_2$ is defined uniquely since otherwise if $u_2'$ had the same property we would have $(u_2-u_2')I^{2\ell-1}=0$ in $C_{2\ell+1}.$ Hence, $(u_2-u_2') \in (J:I^{2\ell-1})_2 /J_2=0.$ We now propagate this upwards and repeat the process until $A_\ell=R_\ell$ and $B_{\ell+1}=I_{\ell+1}$ are recovered.
We argue by induction on $m$. Suppose that the polynomial structure on $A_{m-1}$ has been recovered, where $2\leq m\leq \ell$. The map $A_{m-1}\times B_1\to A_m$ recovers $I_m\subset A_m$, so it remains to recover the element $u_m\in A_m$ corresponding to $w^m$. We define $u_m$ by requiring, for every $y_1,\ldots,y_{2\ell+1-m}\in I_1$, that $$
\nu (u_my_1\cdots y_{\ell+1-m},y_{\ell+2-m}\cdots y_{2\ell+1-m})= \nu (w^{m-1}y_1\cdots y_{\ell-m+2},wy_{\ell-m+3}\cdots y_{2\ell+1-m}).$$
Existence follows from associativity. If $u_m'$ is another solution, then $$(u_m-u_m')(I^{2\ell+1-m})_{2\ell+1-m}=0,$$ and hence $$u_m-u_m'\in \frac{(J:I^{2\ell+1-m})_m}{J_m}=0$$
where the last equality follows from Lemma \ref{lemm: colon-low-degree}, since $m+(2\ell+1-m)-1=2\ell<\sigma-d+2$. Thus $u_m$ is uniquely determined, and induction recovers the polynomial structures on $A_2,\ldots,A_\ell$. From now on one proceeds as in Case 1.

To finish Case 2 we still need to handle the situation when $t=d-1.$ The idea is to stop earlier in the upward iteration. Indeed, using $\nu:B_d\times A_{d-1}\to B_{2d-1}$ one can recover as before the polynomial structure on $A_{d-2}.$ Then one uses $B_1\times A_{d-2}\to A_{d-1}$ to give a (partial) multiplication structure $I_{d-1}\to A_{d-1}.$ This then gives $J_{d-1}$ immediately as its kernel so $J$ is recovered.

Eventually, in both Cases 1 and 2 one either recovers $J$ (up to projective equivalence) or the natural quotient map $$\beta_{d}:I_{d}\longrightarrow B_{d}\simeq (I/J)_{d}.
$$ But the latter case still determines $J.$ Indeed, $\ker(\beta_{d})=J_{d}$, and hence $J_{d}$ is recovered. We then recover $J_{d-1}=\{g\in I_{d-1}\mid R_1g\subseteq J_d\}$, where the reverse inclusion follows from the non-degeneracy in the first factor of $(I/J)_{d-1}\times(R/J)_1\to(I/J)_d$ given by Corollary~\ref{cor: macaulay}. 

Since the Jacobian ideal is generated by its degree $(d-1)$ part, this recovers $J$ (up to projective equivalence). Finally, the theorem follows from Corollary \ref{cor: recover-from-jacobian} and Proposition~\ref{prop:recover-cubic}.
\end{proof}

We prove the remaining case by adapting the methods of \cite{Cox-Green} in the nodal case.

\begin{prop} \label{prop:Cox-Green-method}
    If $d = 2k > 4$ is an even integer and $\gcd(n+1, d) = k$, the period map $\cP_{n,d}^{\textnormal{1-node}}$ is generically injective.
\end{prop}

As we stated in the remark above, running the symmetrizer lemmas gives the multiplication maps
$$ A_{k} \times B_{2k} \to A_{3k}, \qquad \text{ and } \qquad A_{k} \times B_{k} \to B_{2k}.$$
The last $A_{3k}$ could be $B_{3k}$ but it does not affect running the symmetrizer lemma. As we mentioned before, the problem lies in recovering the algebra structure on $A_{k}$. As in \cite{Cox-Green}, it is enough to identify the base point free codimension 1 subspaces $W \subset A_{k}$ since they are exactly the points of the Veronese image $\PP(A_{1}\dual) \to \PP(A_{k}\dual)$.

\begin{lemm} \label{lemm:determining-base-point-free-subspace}
    A codimension 1 subspace $W \subset (R/J)_{k}$ is base point free if and only if the following sequence is exact on the middle:
    $$ \bigwedge^{2} W \otimes (I/J)_{k} \to W \otimes (I/J)_{2k} \to (R/J)_{3k},$$
    where the first map is given by $(w_{1} \wedge w_{2})\otimes v \mapsto w_{1} \otimes w_{2}v - w_{2}\otimes w_{1} v$, and the second map is given by multiplication.
\end{lemm}
\begin{proof}
    Suppose $W$ is base point free. The vanishing of the Koszul cohomology in \cite{Green:Koszul} tells us that
    $$ \bigwedge^{2} W \otimes R_{k} \to W \otimes R_{2k} \to R_{3k}$$
    is exact on the middle. From this, one can deduce that the sequence
    $$ \bigwedge^{2} W \otimes I_{k} \to W \otimes I_{2k} \to I_{3k}$$
    is exact at the middle as in the proof of Theorem \ref{thm: nodalsym}. Then the exactness follows from considering the diagram
    $$ \begin{tikzcd}
        \bigwedge^{2} W \otimes I_{k} \ar[r] \ar[d, equal] &  W \otimes I_{2k} \ar[r, "h"] \ar[d, two heads, "q_{2}"] & I_{3k} \ar[d, two heads, "q_{3}"] \\
        \bigwedge^{2} W \otimes (I/J)_{k} \ar[r]  &  W \otimes (I/J)_{2k} \ar[r]  & (I/J)_{3k} 
    \end{tikzcd}$$
    and verifying $h(\ker q_{2}) = \ker q_{3}$. This follows from
    $$ W \cdot J_{2k} = W \cdot R_{1} \cdot J_{d-1} = R_{k+1} \cdot J_{d-1} = J_{3k},$$
    since $J$ is generated in degree $d-1$ and $W$ is base point free. Note that $d - 1 > k+1$ since $d > 4$.
    
    For the converse, suppose $W$ has a base point. 
    As in \cite{Cox-Green}, we consider the diagram
    $$ \begin{tikzcd}
        \bigwedge^{2} W \otimes (I/J)_{k} \ar[r] & W \otimes (I/J)_{2k} \ar[r] & W \cdot (I/J)_{2k} \subset (I/J)_{3k} \\
        \bigwedge^{2} W \otimes I_{k} \ar[r] \ar[u, equal] & W \otimes I_{2k} \ar[r, two heads] \ar[u] & W \cdot I_{2k} \subset I_{3k}\ar[u] \\
        & W \otimes J_{2k} \ar[r, "q"]\ar[u] & W \cdot I_{2k} \cap J_{3k} \ar[u].
    \end{tikzcd}$$
    If the sequence on the top row were exact on the middle, then a simple diagram chase implies that the bottom horizontal map $q$ is surjective. This means that
    $$ W \cdot J_{2k} = W \cdot I_{2k} \cap J_{3k}.$$
    If $W \neq I_{k}$, after applying a linear change of coordinates, we can assume that $W = I_{k}'$, where $I'= (w,x_{2},\ldots, x_{n})$. Then we are asking whether we have $$ (I' \cdot J)_{3k} = (I \cdot I' \cap J)_{3k}.$$
    We write the defining equation of the hypersurface to be
    $$ f = w^{2k-2} (x_{1}^{2} + \ldots + x_{n}^{2}) + (\text{lower order terms with respect to } w). $$
    A simple calculation analyzing the monomials appearing in the partial derivatives of $f$ shows that $(I \cdot I' \cap J)_{3k} = (I' \cap J)_{3k}$ and this space has codimension one in $J_{3k}$ since the base point of $I'$ is not in the base locus of $J$. The vanishing of low degree Koszul cohomology in \cite{Dimca-syzygy}*{Theorem 1.1 and Theorem 1.2} shows that the maps $I_{k+1}' \otimes J_{2k-1} \to I_{k+1}' \cdot J_{2k-1}$ and $R_{k+1} \otimes J_{2k-1} \to J_{3k}$ are both isomorphisms, since there are no relations between the generators of the Jacobian ideal in degree $k+1$. This shows that $(I' \cdot J)_{3k}$ has codimension $\dim J_{2k-1} = n+1$ in $J_{3k}$ and therefore $q$ cannot be surjective.
    
    If $W = I_{k}$, we are asking whether $(I \cdot J)_{3k} = (I^{2} \cap J)_{3k}$. Using the expression of $f$, one can check that we have a surjection $J_{3k} \to (I/I^{2})_{3k}$. Therefore, $(I^{2} \cap J)_{3k}$ has codimension $n$ in $J_{3k}$. As in the previous case, $(I\cdot J)_{3k}$ has codimension $n+1$ in $J_{3k}$ and $q$ cannot be surjective.
\end{proof}

\begin{proof}[Proof of Proposition \ref{prop:Cox-Green-method}]
    Lemma \ref{lemm:determining-base-point-free-subspace} recovers the algebra structure on $A_{k}$ hence on $B_{2k} \simeq (I/J)_{d}$. Then the natural quotient map $I_{d} \to (I/J)_{d}$ is recovered and we can argue as in the proof of the previous theorem.
\end{proof}

\begin{proof}[Proof of Theorem \ref{theo:main-theorem}]
    Combine Theorem \ref{thm: t=1}, Theorem \ref{theo:main-thm-modulo-cox-green}, and Proposition \ref{prop:Cox-Green-method}.
\end{proof}

\section{Discussion on the Baily--Borel compactification} \label{section:Baily-Borel}
We quickly recall the construction of the Baily--Borel compactification in \cite{BFMT25}. Though the machinery works in a slightly more general set-up, we address the construction in the following situation which suffices for our purpose.

Consider an integral polarized pure variation of Hodge structure on $X \setminus D$, where $X$ is a smooth projective variety and $D$ is an snc divisor on $X$. Let $Y$ be the image of the associated period map. In this set-up, \cite{BFMT25} constructs the compactification of the period image $Y^{\textnormal{BB}}$ in three steps. First, if necessary, go to a finite cover $(\widetilde{X}, \widetilde{D})$ of $X$ so that the local monodromies of the variation of Hodge structure become unipotent and show that the Schmid extension of the Griffiths line bundle $\eta$ is semi-ample \cite{BFMT25}*{Theorem 4.1} on $\widetilde{X}$ (see \cite{BFMT25}*{\S1.1.1} for the definition of the Griffiths line bundle). Then show that a certain power of the Griffiths bundle descends to $X$ \cite{BFMT25}*{Remark 4.10}. After obtaining the ample model of the Griffiths line bundle, the Baily--Borel compactification of the period image can be constructed by an extra finite quotient process described in \cite{BFMT25}*{\S5}. The last part, especially the analytic structure of the Baily--Borel compactification, seems to be very subtle. Considering the normalization $(\overline{\cM}_{n,d}^{\textnormal{BB}})^{\nu}$ avoids addressing this issue in our case. We also remark that the resulting compactification only depends on the variation of Hodge structure on $X \setminus D$ and does not depend on the choice of the compactification.

\begin{proof}[Proof of Proposition \ref{prop:GIT-as-Proj-of-Griffiths}]
Generic injectivity over the smooth locus implies that the map $\overline{\cP}_{n,d} \colon \overline{\cM}_{n,d}^{\textnormal{GIT}} \dashrightarrow (\overline{\cM}_{n,d}^{\textnormal{BB}})^{\nu}$ is birational. Note the nodal locus is in the domain of definition of the compactified period map by \cite{park2026:period-map-domain-defi}. Let $U$ be as in the statement. Since $U$ is normal we obtain a lift $U\to (\overline{\cM}_{n,d}^{\textnormal{BB}})^{\nu}$. By Zariski's Main Theorem in order to show that the restriction of the map to the locus $U$ is an open immersion, it suffices to show that it is quasi-finite on this locus.

Suppose by contradiction a fiber contains an irreducible curve $C.$ Since $C$ passes through $U$ either a general point corresponds to a smooth hypersurface or to a hypersurface with exactly $r>0$ nodes.

We consider the case when $C$ meets the smooth locus $\cM_{n,d}$. Since the family varies nontrivially in moduli, the infinitesimal Torelli theorem for smooth hypersurfaces implies that the restriction of the period map to $C \cap \cM_{n,d}$ has nonzero differential at a general point. This contradicts the assumption that $C$ is contracted.

Now for the second case, we first claim that the intersection-cohomology periods are constant along $C.$ We pass to a finite cover of the ambient parameter space so that the local monodromies are unipotent, take a log resolution of the boundary, and replace $C$ by an irreducible curve above it mapping generically finitely onto $C$, still denoted by $C$. Since the induced map of Baily--Borel compactifications is finite, $C$ is still contracted. Let $H_\textnormal{lim}$ be the primitive limit middle cohomology of a smoothing of a nodal hypersurface $X$ with $r$ nodes.
By \cite[Lemma 5.9]{BFMT25} since all members on $C$ have the same point in $\overline{\cM}_{n,d}^{\textnormal{BB}}$ the weight-graded pieces of $H_\textnormal{lim}$ have the same isomorphism class along $C.$ 

If $n$ is odd, $X$ is a rational homology manifold and $H_{\lim} \simeq \IH_{\prim}^{n-1}(X, \QQ) \oplus \QQ\left(-\frac{n-1}{2}\right)^{\oplus r}$. If $n$ is even, then $\IH_{\prim}^{n-1}(X, \QQ) \simeq \gr_{n-1}^{W} H_{\lim}$. Putting these together, and by cancelling the Tate summands we have that the intersection-cohomology periods are constant along $C$. Similarly to the previous case, by the nodal infinitesimal Torelli (Proposition \ref{prop:infinitesimal-Torelli}) the differential of the period map defined generically on $C$ given by the intersection cohomology is immersive at a single point.

For the second part of the proposition, note that $\overline{\cM}_{n,d}^{\textnormal{GIT}}$ is a $\QQ$-factorial variety with Picard rank 1, and that $\cM_{n,d}^{\leq \textnormal{1-node}}$ contains all codimension one points of $\overline{\cM}_{n,d}^{\textnormal{GIT}}$ by \cite{park2026:period-map-domain-defi}*{Proposition 4.1}. Therefore, the polarization on $(\overline{\cM}_{n,d}^{\textnormal{BB}})^{\nu}$ given by the Griffiths line bundle restricts to the GIT polarization up to a positive constant multiple. Here we also write $\eta$ for its extension as a $\QQ$-line bundle to $\overline{\cM}_{n,d}^{\textnormal{GIT}}$. Since the complement of $U$ in $(\overline{\cM}_{n,d}^{\textnormal{BB}})^\nu\setminus\cH$ also has codimension at least two, the assertion immediately follows from the observation
$$ H^0((\overline{\cM}_{n,d}^{\textnormal{BB}})^\nu\setminus\cH,\eta^{\otimes m}) = H^0(U,\eta^{\otimes m}) = H^0(\overline{\cM}_{n,d}^{\textnormal{GIT}},\eta^{\otimes m}).$$
The last assertion follows from the fact that the section ring of the GIT moduli space is finitely generated.
\end{proof}

\begin{rema}
    We note that the only two ingredients for the proof above are the generic Torelli for smooth hypersurfaces and the infinitesimal Torelli for nodal hypersurfaces. However, the generic Torelli theorem for one-nodal hypersurfaces gives a better description of the map $\overline{\cP}_{n,d}$ on $\cM_{n,d}^{\textnormal{1-node}}$ in terms of the period map $\cP_{n,d}^{\textnormal{1-node}}$. As in \cite{BFMT25}*{Lemma 5.9}, two points in the boundary $\cM_{n,d}^{\textnormal{1-node}}$ with non-isomorphic unpolarized rational Hodge structures cannot be mapped to the same point in $ \overline{\cM}_{n,d}^{\textnormal{BB}}$. This shows that if $(n,d)$ does not belong to the list of the exceptions of Theorem \ref{theo:main-theorem}, the restriction of the map $\overline{\cP}_{n,d}$ to $\cM_{n,d}^{\textnormal{1-node}}$ is also generically injective, arguing as in Remark \ref{rema:rational-unpolarised}.
\end{rema}

\begin{rema}
We do not, however, claim that the period map $\cP_{n,d}^{\textnormal{1-node}}$ on the one-nodal locus is globally identified with the restriction $\overline{\cP}_{n,d}|_{\cM_{n,d}^{\textnormal{1-node}}}$ of the extended period map to the Baily--Borel compactification. The comparison obtained from \cite{BFMT25} concerns unpolarized rational Hodge structures and does not establish compatibility with the integral lattices and polarizations. A priori, the map to $ \overline{\cM}_{n,d}^{\textnormal{BB}}$ may have different fibers from $\cP_{n,d}^{\textnormal{1-node}}$ at special points.
\end{rema}

\bibliographystyle{alpha}
\bibliography{Reference}

\end{document}